\documentclass[10pt,american,preprint]{elsarticle}
\makeatletter
\def\ps@pprintTitle{%
 \let\@oddhead\@empty
 \let\@evenhead\@empty
 \def\@oddfoot{\centerline{\thepage}}%
 \let\@evenfoot\@oddfoot}
\makeatother

\usepackage[margin=1in]{geometry}

\usepackage{xcolor}
\usepackage{lipsum}

\usepackage{changepage}
\usepackage{centernot}

\usepackage[T1]{fontenc}
\usepackage[latin9]{luainputenc}
\usepackage{amsmath}
\usepackage{amsthm}
\usepackage{amssymb}
\usepackage{stmaryrd}
\usepackage{esint}
\usepackage{nameref}
\usepackage{hyperref} 
\usepackage{cleveref} 

\usepackage[shortlabels]{enumitem}
\usepackage{chngcntr}

\usepackage{mathrsfs}

\newsavebox{\foobox}

\usepackage{graphicx,amssymb}

\usepackage{array}
\newcolumntype{M}[1]{>{\centering\arraybackslash}m{#1}}

\usepackage{bbm} 
\makeatletter
\numberwithin{equation}{section}
\theoremstyle{plain}
\newtheorem{thm}{\protect\theoremname}[section]

\theoremstyle{plain*}
\newtheorem*{thm*}{\protect\theoremname}

\theoremstyle{plain}
\newtheorem{lem}[thm]{\protect\lemmaname}
  
\theoremstyle{plain*}
\newtheorem*{lem*}{\protect\lemmaname}  
  
  \theoremstyle{plain}

    \theoremstyle{plain*}
  \newtheorem*{prop*}{\protect\propositionname}

\theoremstyle{remark}
\newtheorem{question}[thm]{Question}
\theoremstyle{remark*}
\newtheorem*{question*}{Question} 
\theoremstyle{remark}
\newtheorem{rem}[thm]{\protect\remarkname}
\theoremstyle{remark*}
\newtheorem*{rem*}{\protect\remarkname}
\theoremstyle{remark}

\theoremstyle{remark*}
\newtheorem*{example*}{\protect\examplename}

\theoremstyle{plain}

\providecommand{\corollaryname}{Corollary}
  
\theoremstyle{definition}
  
\makeatother

\theoremstyle{plain}

\providecommand{\principlename}{Principle}

\theoremstyle{plain} 
\newcommand{\thistheoremname}{}
\newtheorem{genericthm}[thm]{\thistheoremname}

\newtheorem*{genericthm*}{\thistheoremname}
\newenvironment{namedthm*}[1]
  {\renewcommand{\thistheoremname}{#1}%
   \begin{genericthm*}}
  {\end{genericthm*}}

\makeatother

\usepackage{babel}
 \providecommand{\lemmaname}{Lemma}
  \providecommand{\propositionname}{Proposition}
  \providecommand{\remarkname}{Remark}
\providecommand{\theoremname}{Theorem}

\newcommand{\R}{\mathbb{R}}
\newcommand{\N}{\mathbb{N}}
\newcommand{\Q}{\mathbb{Q}}
\newcommand{\Z}{\mathbb{Z}}

\newcommand\precdot{\mathrel{\ooalign{$\prec$\cr
  \hidewidth\raise0ex\hbox{$\cdot\mkern0.5mu$}\cr}}}
\newcommand\preceqdot{\mathrel{\ooalign{$\preceq$\cr
  \hidewidth\raise0.225ex\hbox{$\cdot\mkern0.5mu$}\cr}}}

\usepackage{fancyhdr}

\title{Odd polynomials and a new variant of the polynomial Szemer{\'e}di theorem}

\begin{document}
\author{V. Bergelson and R. Zelada}
\begin{abstract}
In recent work by Bergelson and Zelada \cite{BerZel_JCTA_iteratedDifferences2021}, new notions of largeness for subsets of $\Z$, called  A-$\Delta_m^*$, $m\in\N$,  were introduced and used 
to 
obtain new results and strengthen some known results
in the theory of polynomial recurrence, including a variant of the Furstenberg-S{\'a}rk{\"o}zy theorem for odd polynomials. In this paper, we extend these results to multiple recurrence.\\
One of our main theorems shows that for any positive integers $d,D,\ell,M$ and  any non-constant polynomials $p_1,...,p_\ell\in\Z[x_1,...,x_d]$,
one has that (I) for
any $\vec v_1,\ldots,\vec v_\ell\in\Z^D$, and any  $E\subseteq\Z^D$ with positive upper Banach density, the set 
$$
\{\vec n\in\Z^d\,|\,E\cap(E-p_1(\vec n)\vec v_1)\cap\cdots\cap(E-p_\ell(\vec n)\vec v_\ell)\neq \emptyset\},
$$
 is A-$\Delta_M^*$ if and only if  (II) $p_1,\ldots,p_\ell$ are odd, linearly independent, and of degree at most $2M-1$. This fact complements the IP-polynomial Szemer{\'e}di theorem \cite{berMcCuIPPolySzemeredi}
by showing that families of odd polynomials possess recurrence properties that arbitrary families of polynomials do not.
We also prove that, somewhat surprisingly, for any non-constant polynomials $p_1,...,p_\ell\in\Z[x_1,...,x_d]$, the following conditions are equivalent: (1) The polynomials $p_1,\ldots,p_\ell$ are $\Q$-linearly independent, odd, and of  degree at most $2M-1$, (2)   for any probability space $(X,\mathcal A,\mu)$, any invertible, commuting, $\mu$-preserving transformations $T_1,\ldots,T_\ell$, any $A\in\mathcal A$, and any $\epsilon>0$, the set
$$
\{\vec n\in\Z^d\,|\,\mu(A\cap T_1^{-p_1(\vec n)}A\cap\cdots\cap T_\ell^{-p_\ell(\vec n)}A)>\mu^{\ell+1}(A)-\epsilon\}
$$
is A-$\Delta_M^*$, and (3) every set of the form $\{\vec n\in\Z^d\,|\,A\cap T_1^{-p_1(\vec n)}A\cap \cdots\cap T_\ell^{-p_\ell(\vec n)}A\neq \emptyset\}$ with $\mu(A)>0$ is A-$\Delta_M^*$. 
\end{abstract}
\maketitle
\section{Introduction}
A set $E\subseteq \N=\{1,2,...\}$ is called a $\Delta_1$ set if it is of the form  
$E=\{n_j-n_i\,|\,i<j\}$, where $(n_k)_{k\in\N}$ is an increasing sequence in $\N$.
A set $E\subseteq \N$ is called  $\Delta_1^*$ if it has a non-empty intersection with every $\Delta_1$ set, and is called an  A-$\Delta_1^*$ set ("almost" $\Delta_1^*$ set) if $E\cup F$ is a $\Delta_1^*$ set for some 
$F\subseteq \N$ with zero upper Banach density (for a set $F\subseteq \N$, its upper Banach density is defined by $d^*(F):=\limsup_{N-M\rightarrow\infty}\frac{|F\cap \{M+1,...,N\}|}{N-M}$).
One can similarly introduce $\Delta_m$ sets, $\Delta_m^*$ sets, and A-$\Delta_m^*$ sets for each $m\in\N$ (see \cite{BerZel_JCTA_iteratedDifferences2021}). For example, when $m=2$, a $\Delta_2$ set is a set of the form 
$
\{(n_{k_4}-n_{k_3})-(n_{k_2}-n_{k_1})\,|\,k_1<\cdots<k_4\}$, where $(n_k)_{k\in\N}$ is an increasing sequence in $\N$.
A set $E$ is a $\Delta_2^*$ set if it has a non-trivial intersection with every $\Delta_2$ set, and 
$E$ is an A-$\Delta_2^*$ set if $E\cup F$ is a $\Delta_2^*$ set for some $F\subseteq \N$ with zero upper Banach density.
The notions of $\Delta_m^*$ and A-$\Delta_m^*$ form a natural addition to the family of "notions of largeness". In particular, $\Delta_m^*$ and A-$\Delta_m^*$ sets are syndetic, meaning that they have bounded gaps. Moreover, if $E,F\subseteq \N$ are both $\Delta_m^*$ (correspondingly  A-$\Delta_m^*$) their intersection also is. It is worth noting that for every $m\in\N$, every $\Delta_m^*$ set is $\Delta_{m+1}^*$ and every A-$\Delta_m^*$ set is A-$\Delta_{m+1}^*$.\\
It was shown in \cite{BerZel_JCTA_iteratedDifferences2021} that $\Delta_m^*$ sets and A-$\Delta_m^*$ sets are well suited for the study of, correspondingly, Diophantine approximations and polynomial recurrence involving odd polynomials.
It was also shown in  \cite{BerZel_JCTA_iteratedDifferences2021} that for any $m\geq 2$ the families of sets having the $\Delta_m^*$ and the A-$\Delta_m^*$  properties are in general position with the family of IP$^*$ sets\footnote{
For every  $m\in\N$, one can find  an IP$^*$ set  which is not A-$\Delta_m^*$ and an A-$\Delta_m^*$ set which is not IP$^*$ \cite{BerZel_JCTA_iteratedDifferences2021}. One can also show that every $\Delta^*$ set is IP$^*$ but not every IP$^*$ set is a $\Delta^*$ set. Furthermore, for every $m>1$, there is a $\Delta_m^*$ set which is not IP$^*$ and an IP$^*$ set which is not $\Delta_m^*$ \cite{BerZel_JCTA_iteratedDifferences2021}.}. 
A set $E\subseteq \Z$ is called IP$^*$  if for any increasing sequence $(n_k)_{k\in\N}$ in $\N$ one can find a $t\in\N$ and $k_1<\cdots<k_t$ for which 
$$
n_{k_1}+\cdots+n_{k_t}\in E.
$$
Sets with the IP$^*$ property play a well-recognized role in the theory of 
 Diophantine approximations and in ergodic Ramsey theory (\cite{FurWeiss1988Diophantine}, \cite{FKIPSzemerediLong},\cite{berMcCuIPPolySzemeredi},\cite{BHMDiophantineVIP2005}).  \\
 For any invertible probability measure preserving system $(X,\mathcal A,\mu,T)$, any $A\in\mathcal A$, any $p\in\Z[x]$, and any $\epsilon>0$, we let
\begin{equation}
R_\epsilon^p(A):=\{n\in\N\,|\,\mu(A\cap T^{-p(n)}A)>\mu^2(A)-\epsilon\}.
\end{equation}
It was proved in \cite{BFM} that for any $p\in\Z[x]$ with $p(0)=0$, every set of the form $R_\epsilon^p(A)$ is IP$^*$. This result was complemented in \cite{BerZel_JCTA_iteratedDifferences2021} by Theorem 1.7, which established that if $p$ is an odd polynomial, then sets of the form $R_\epsilon^p(A)$ are $A$-$\Delta_m^*$ for some $m\in\N$. Moreover, the following theorem can be derived from the results obtained in \cite{BerZel_JCTA_iteratedDifferences2021}.
\begin{thm}\label{0.thm:precursor}
Let $M\in\N$ and let $p\in\Z[x]$ be a non-constant polynomial. The following statements are equivalent:
\begin{enumerate}[(i)]
    \item $p$ is an odd polynomial of degree at most $2M-1$. 
    \item For every invertible probability measure preserving system $(X,\mathcal A,\mu,T)$, every $A\in\mathcal A$, and every $\epsilon>0$, the set $R_\epsilon^{p}(A)$ is A-$\Delta_M^*$.
\end{enumerate}
\end{thm}
\begin{rem}
    The implication (i)$\implies$(ii) in Theorem \ref{0.thm:precursor} follows from \cite[Theorem 1.7]{BerZel_JCTA_iteratedDifferences2021}. As for the implication (ii)$\implies$(i), one can prove the contrapositive by considering an irrational rotation on the torus $\mathbb T=\R/\Z$ and adapting the argument employed in the proof of \cite[Lemma 8.3]{BerZel_JCTA_iteratedDifferences2021}.
\end{rem}
Our goal in this paper is to establish  a  generalization of Theorem \ref{0.thm:precursor} which deals with multiple recurrence involving commuting measure preserving transformations. Since our generalization of Theorem \ref{0.thm:precursor} involves  polynomials in $\Z[x_1,...,x_d]$, we need to introduce first the pertinent  variants of the notions of $\Delta_m^*$ and A-$\Delta_m^*$ for subsets of $\Z^d$.\\
    Let $d\in\N$. We define the function $\partial:\bigcup_{m\in\N} (\Z^d)^{2^m}\rightarrow \Z^d$ recursively  as follows:
\begin{enumerate}
    \item When $m=1$, we have that for any $\vec n_1,\vec n_2\in\Z^d$, $\partial(\vec n_1,\vec n_2)=\vec n_2-\vec n_1$.
    \item For any $m>1$ and any $\vec n_1,...,\vec n_{2^m}\in\Z^d$, 
    $\partial(\vec n_1,...,\vec n_{2^m})=\partial(\vec n_{2^{m-1}+1},...,\vec n_{2^m})-\partial(\vec n_1,...,\vec n_{2^{m-1}}).$
\end{enumerate}
So, for example, when $d=2$, 
$$\partial((7,1),(3,1),(2,2),(1,1))=\partial((2,2),(1,1))-\partial((7,1),(3,1))=(-1,-1)-(-4,0)=(3,-1).$$
For every $m\in\N$, a set   $E\subseteq \Z^d$ is a $\Delta_m$ set if there is an unbounded sequence $(\vec n_k)_{k\in\N}$ in $\Z^d$ such that 
$$E=\{\partial(\vec n_{k_1},...,\vec n_{k_{2^m}})\,|\,k_1<\cdots <k_{2^m}\},$$
The set $E$ is a $\Delta_m^*$ set if it has a non-trivial intersection with every $\Delta_m$ set and it is  an A-$\Delta_m^*$ set if there is a set $F\subseteq \Z^d$ with $d^*(F)=0$ such that $E\cup F$ is $\Delta_m^*$. Here, $d^*(F)$, the upper Banach density of $F$, is defined by 
$$
d^*(F):=\limsup_{\substack{N_j-M_j\rightarrow\infty\\ j\in\{1,...,d\}}}\frac{|F\cap\prod_{j=1}^d\{M_j+1,...,N_j\}|}{\prod_{j=1}^d(N_j-M_j)}.$$
By invoking Ramsey's theorem, one can show that for each $m\in\N$, the families of $\Delta_m^*$ sets and A-$\Delta_m^*$ sets have the finite intersection property (cf. Lemma 9.5 and Proposition 9.6 in \cite{FBook}). Furthermore, if $E\subseteq \Z^d$ is  $\Delta_m^*$ or A-$\Delta_m^*$ for some $m\in\N$, then it is $\Delta_M^*$ or, respectively, A-$\Delta_M^*$ for each $M>m$. We remark that every $\Delta_m^*$ set is an A-$\Delta_m^*$ set and that every A-$\Delta_m^*$ set  is syndetic, meaning that finitely many of its translates cover $\Z^d$. 
\\

Recall that   a polynomial $p\in \Z[x_1,...,x_d]$ is odd if and only if $-p(\vec x)=p(-\vec x)$ for each $\vec x\in\Z^d$, and that  the degree of $p\in\Z[x_1,...,x_d]$ is  the largest sum of the exponents in any of its monomials (notice that $p$ is odd if and only if each of its monomials has odd degree). We are ready now to formulate the desired generalization of  Theorem \ref{0.thm:precursor}. 
\begin{thm}\label{0.MainResult}
    Let $d,\ell,M\in\N$ and let $p_1,...,p_\ell\in\Z[x_1,...,x_d]$ be non-constant polynomials. The following statements are equivalent:
    \begin{enumerate}[(i)]
    \item The polynomials $p_1,...,p_\ell$ are odd, $\Q$-linearly independent, and $\max_{1\leq j\leq \ell}\deg(p_j)\leq 2M-1$.
    \item For any probability space $(X,\mathcal A,\mu)$, any invertible and commuting $\mu$-preserving transformations $T_1,...,T_\ell$, any $A\in\mathcal A$ with $\mu(A)>0$, and any $\epsilon>0$, the set
    \begin{equation}\label{0.eq:LargeReturnsDefn}
R_\epsilon^{p_1,...,p_\ell}(A):=\{\vec n\in\Z^d\,|\,\mu(A\cap T_1^{-p_1(\vec n)}A\cap \cdots\cap T_\ell^{-p_\ell(\vec n)}A)>\mu^{\ell+1}(A)-\epsilon\}
    \end{equation}
    is A-$\Delta_M^*$. 
\item For any probability space $(X,\mathcal A,\mu)$, any invertible and commuting $\mu$-preserving transformations $T_1,...,T_\ell$ and any $A\in\mathcal A$ with $\mu(A)>0$,  the set
    \begin{equation}\label{0.eq:PositiveReturnsDefn}
R_{>0}^{p_1,...,p_\ell}(A):=\{\vec n\in\Z^d\,|\,\mu(A\cap T_1^{-p_1(\vec n)}A\cap \cdots\cap T_\ell^{- p_\ell(\vec n)}A)>0\}
    \end{equation}
    is A-$\Delta_M^*$. 
    \end{enumerate}
\end{thm}
\begin{rem}\label{0.rem:EvenFailure}
     We remark that the implication (iii)$\implies$(i) in Theorem \ref{0.MainResult} admits the following somewhat stronger variant which follows from the (proof of the) implication (iii)$\implies$(i) in Theorem \ref{1.thm:Diophantine} below: 
    \begin{adjustwidth}{1em}{1em}
    Let $d,\ell\in\N$ and let  $p_1,...,p_\ell\in \Z[x_1,...,x_d]$ be non-constant polynomials. Suppose that at least one of $p_1,...,p_\ell$ is not an odd polynomial. Then  there is a set of the form $R_{>0}^{p_1,...,p_\ell}(A)$ such that, for each $m\in\N$, it is not A-$\Delta_m^*$. 
    \end{adjustwidth}
\end{rem}
To fully appreciate  Theorem \ref{0.MainResult}, one must compare and contrast it with the multiple-recurrence results involving the notions of IP$^*$ and A-IP$^*$ in $\Z^d$. A set $E\subseteq \Z^d$ is called IP$^*$ if for any unbounded sequence $(\vec n_k)_{k\in\N}$ in $\Z^d$ one can find  $t\in\N$ and $k_1<\cdots<k_t$  with $\vec n_{k_1}+\cdots+\vec n_{k_t}\in E$.  A set $E\subseteq \Z^d$ is called an A-IP$^*$ set if there is  a set $F\subseteq  \Z^d$ with $d^*(F)=0$  such that $E\cup F$ is IP$^*$.  The classes of IP$^*$ sets and A-IP$^*$ sets have the finite intersection property and each of their members is syndetic \cite[pp. 501 and 502]{AlmostIPBerLeib}.\\  

We formulate now two results which are relevant for our discussion. 
 The first of these results is a modified version of Theorem 1.16 in \cite{BerZel-NiceRecurrence}. The second is a consequence of the IP-polynomial Szemer{\'e}di theorem \cite{berMcCuIPPolySzemeredi}. 
\begin{thm}[Theorem 1.16 in \cite{BerZel-NiceRecurrence}]\label{0.BZMAinResult}
    Let $d,\ell\in\N$ and let $p_1,...,p_\ell\in\Z[x_1,...,x_d]$ be non-constant polynomials with zero constant term. The following statements are equivalent. 
    \begin{enumerate}[(i)]
    \item The polynomials $p_1,...,p_\ell$ are $\Q$-linearly independent. 
    \item For any probability space $(X,\mathcal A,\mu)$, any invertible and commuting $\mu$-preserving transformations $T_1,...,T_\ell$, any $A\in\mathcal A$, and any $\epsilon>0$, the set
    \begin{equation}
        R_\epsilon^{p_1,...,p_\ell}(A)=\{\vec n\in\Z^d\,|\,\mu(A\cap T_1^{-p_1(\vec n)}A\cap \cdots\cap T_\ell^{-p_\ell(\vec n)}A)>\mu^{\ell+1}(A)-\epsilon\}
    \end{equation}
    is an {\rm A-IP$^*$} set
        \item For any probability space $(X,\mathcal A,\mu)$,
    any invertible and commuting $\mu$-preserving transformations $T_1,...,T_\ell$, any $A\in\mathcal A$, any $\epsilon>0$, and any $j\in\{1,...,\ell\}$, there exists an $\vec n\in R_\epsilon^{p_1,...,p_\ell}(A)$ for which $p_j(\vec n)\neq 0$.  
\end{enumerate}
\end{thm}
\begin{thm}\label{0.thm:IPPolySzemerediThm}
    Let $p_1,...,p_\ell\in\Z[x_1,...,x_d]$ be non-constant polynomials with zero constant term. Every set of the form $R_{>0}^{p_1,...,p_\ell}(A)$ is IP$^*$, where $R_{>0}^{p_1,...,p_\ell}(A)$ is as defined in \eqref{0.eq:PositiveReturnsDefn}. 
\end{thm}
\begin{rem}
In light of Theorem \ref{0.thm:IPPolySzemerediThm} it is natural to ask if the A-IP$^*$ property in item (ii) of Theorem \ref{0.BZMAinResult} can be upgraded to IP$^*$. In the case that $\ell=1$, the results in \cite{BFM} show that every set of the form $R_\epsilon^p(A)$ is IP$^*$ (provided $p\in\Z[x_1,...,x_d]$ vanishes at zero). However, as shown in \cite[Theorem 1.10]{BerZel-NiceRecurrence}, when $\ell>1$,  for any $d\in\N$ and any family of non-constant polynomials $p_1,...,p_\ell\in\Z[x_1,...,x_d]$ vanishing at zero, one can find a set of the form $R_\epsilon^{p_1,...,p_\ell}(A)$ which is not IP$^*$ (see \cite[Corollary 1.14]{zelada2025coexistence} for a special case of this result with a simpler proof).
\end{rem}

 We are now in position to discuss the similarities and differences between Theorem \ref{0.MainResult} and Theorems \ref{0.BZMAinResult} and \ref{0.thm:IPPolySzemerediThm}. 
First observe that, by Theorem \ref{0.BZMAinResult}, for any family of $\Q$-linearly independent polynomials $p_1,\ldots,p_\ell\in\Z[x_1,...,x_d]$ with zero constant term, every set of the form $R_\epsilon^{p_1,...,p_\ell}(A)$ is A-IP$^*$.  The conclusion of Theorem \ref{0.MainResult} is different: when the polynomials $p_1,...,p_\ell$ are not only $\Q$-linearly independent but also odd and have degree at most $2M-1$, every set of the form $R_\epsilon^{p_1,...,p_\ell}(A)$ is A-$\Delta_M^*$. As a matter of fact, the A-$\Delta_M^*$ property cannot simply be deduced from the A-IP$^*$ property. Indeed, combining Theorem \ref{0.BZMAinResult} with Remark \ref{0.rem:EvenFailure}, one sees that if $p_1,\ldots,p_\ell$ are $\Q$-linearly independent and at least one of them is not odd, then there exists a set of the form $R_{\epsilon}^{p_1,...,p_\ell}(A)$ which is A-IP$^*$ but fails to be A-$\Delta_m^*$ for every $m\in\N$. Thus, the implication (i)$\implies$(ii) in Theorem \ref{0.MainResult} exhibits a recurrence phenomenon specific to families of odd polynomials.\\
Both Theorems \ref{0.BZMAinResult} and \ref{0.MainResult} reveal non-trivial connections between linear independence of polynomials and, correspondingly, the A-IP$^*$ and A-$\Delta_m^*$ properties of recurrence. For the sets of large returns $R_\epsilon^{p_1,...,p_\ell}(A)$, the linear independence  of the polynomials $p_1,...,p_\ell$ is already forced by a much weaker largeness assumption: item (iii) in  Theorem \ref{0.BZMAinResult} implies that when  all the sets of the form  $R_{\epsilon}^{p_1,...,p_\ell}(A)$ are sufficiently non-trivial---for instance, syndetic or with positive upper Banach density---then $p_1,...,p_\ell$ must be $\Q$-linearly independent. Consequently, the linear independence appearing in item (i) of Theorem \ref{0.MainResult} is not, by itself, a new consequence of the A-$\Delta_M^*$ property of every set of the form $R_\epsilon^{p_1,...,p_\ell}(A)$. \\
The situation is quite different for the sets of positive intersections  $R_{>0}^{p_1,...,p_\ell}(A)$. Theorem \ref{0.thm:IPPolySzemerediThm} asserts that for any polynomials $p_1,...,p_\ell\in\Z[x_1,...,x_d]$ with zero constant term, every set of the form  $R_{>0}^{p_1,\ldots,p_\ell}(A)$ is IP$^*$, regardless of the $\Q$-linear relations between  $p_1,...,p_\ell$. Thus, the IP$^*$ property (and, so, the weaker A-IP$^*$ property)  of the sets of positive intersections $R_{>0}^{p_1,...,p_\ell}(A)$ does not detect the linear independence of $p_1,...,p_\ell$. In contrast, item (iii) of Theorem \ref{0.MainResult} shows that requiring every set of the form $R_{>0}^{p_1,...,p_\ell}(A)$ to be  A-$\Delta_M^*$ forces the polynomials to be odd, $\Q$-linearly independent, and of degree at most $2M-1$. It is worth noting that the bound $2M-1$ on the degree of the $\Q$-linearly independent odd polynomials $p_1,....,p_\ell$ imposes an upper bound on $\ell$. For example, when $d=1$ and $p_1,...,p_\ell$ are $\Q$-linearly independent odd polynomials of degree at most $2M-1$, one has that $\ell\leq M$ (Cf. \cite[Theorem 1.4]{FLW2006kButNotK+1}).\\
Finally, we note that the described above differences between  Theorems \ref{0.BZMAinResult} and \ref{0.thm:IPPolySzemerediThm} and Theorem \ref{0.MainResult} may be linked with the distinct combinatorial principles associated with IP$^*$ sets, A-IP$^*$ sets, and A-$\Delta_m^*$ sets.  While the finite intersection property of IP$^*$ and A-IP$^*$ sets  ultimately rests on Hindman's theorem \cite{hindman2002image}, the corresponding property for A-$\Delta_m^*$ sets follows from the classical Ramsey theorem. This  distinction is also reflected in the proofs: IP-ergodic arguments typically involve IP-limits and families indexed by the non-empty finite subsets of $\N$, whereas our proof of Theorem \ref{0.MainResult} is based on multi-indexed sequences and iterated limits of the form $\lim_{k_1\rightarrow\infty}\cdots\lim_{k_\ell\rightarrow\infty}x_{k_1,...,k_\ell}$.
For further discussion on IP-convergence and convergence of multi-indexed sequences (closely related to limits of the form $\lim_{k_1\rightarrow\infty}\cdots\lim_{k_\ell\rightarrow\infty}x_{k_1,...,k_\ell}$), see \cite{FilipowUnifiedApproach2026}. For other uses of iterated limits in ergodic theory, see, for example,  \cite[Proposition 2.9]{BerZel-UVResultsOfAllOrders},\cite[Proposition 3]{FMZ2026MixingParreau}, \cite[Theorem A]{sucheston1959sequences},\cite[Theorem 5.2]{KSZ2026rigidity}.\\
We conclude the introduction by formulating  a new combinatorial result which will be derived in Section 5 from (the proof of) Theorem \ref{0.MainResult}. 
\begin{thm}\label{0.thm:CombinatorialMultipleRec}
    Let $d,\ell,M\in\N$ and let $p_1,...,p_\ell\in\Z[x_1,...,x_d]$ be non-constant polynomials. The following statements are equivalent:
    \begin{enumerate}[(i)]
    \item The polynomials $p_1,...,p_\ell$ are odd, $\Q$-linearly independent, and $\max_{1\leq j\leq \ell}\deg(p_j)\leq 2M-1$.
   \item For any $D\in\N$,  any directions $\vec v_1,...,\vec v_\ell\in\Z^D$, and any $E\subseteq \Z^D$ with $d^*(E)>0$, the set
    $$
\{\vec n\in\Z^d\,|\,E\cap (E-p_1(\vec n)\vec v_1)\cap \cdots\cap (E-p_\ell(\vec n)\vec v_\ell)\neq \emptyset\}
    $$
is A-$\Delta_M^*$.
\item For   any  $v_1,...,v_\ell\in\Z$, and any $E\subseteq \Z$ with $d^*(E)>0$, the set
    $$
\{\vec n\in\Z^d\,|\,E\cap (E-p_1(\vec n) v_1)\cap \cdots\cap (E-p_\ell(\vec n) v_\ell)\neq \emptyset\}
    $$
is A-$\Delta_M^*$.
    \end{enumerate}
Furthermore, when $\ell\leq 3$ and $p_i-p_j$ is non-constant for any $i\neq j$, one has that (i), (ii), (iii) are also equivalent to 
\begin{enumerate}[(iv)]
    \item For   any $E\subseteq \Z$ with $d^*(E)>0$, the set
    $$
\{\vec n\in\Z^d\,|\,E\cap (E-p_1(\vec n))\cap \cdots\cap (E-p_\ell(\vec n))\neq \emptyset\}
    $$
is A-$\Delta_M^*$.
\end{enumerate}
\end{thm}
The structure of this paper is as follows:
In Section 2, we obtain generalizations of some of the main Diophantine results of \cite{BerZel_JCTA_iteratedDifferences2021} to polynomials in many variables. These results are of interest in their own right and are used in the proofs of Theorems \ref{0.MainResult} and \ref{0.thm:CombinatorialMultipleRec}. 
In Section 3, we establish a general result  dealing with multiple polynomial recurrence which, when combined with the results in Section 2, yields the implication (i)$\implies$(ii) in Theorem \ref{0.MainResult}.
In Section 4, we complete the proof of Theorem \ref{0.MainResult} by establishing the implication (iii)$\implies$(i).
In Section 5, we prove Theorem \ref{0.thm:CombinatorialMultipleRec} and state an open question related  to item (iv) in  Theorem \ref{0.thm:CombinatorialMultipleRec} and the limitations of counterexamples arising from Weyl systems. \\
{\small {\bf Acknowledgments:} Rigoberto Zelada is supported by EPSRC through Joel Moreira's Frontier
Research Guarantee grant, ref. EP/Y014030/1. \\
{\bf AI disclosure:} AI tools were employed in the proof and statement of Lemma \ref{1.lem:LargeLLemma} (specifically, for finding and adjusting  the "correct" constants in the statement of this lemma). AI also provided the argument for finding all possible solutions for equations of the form \eqref{5.eq:LinearDependence}. Furthermore, it suggested using  \eqref{5.eq:LinearDependence} to prove  
Lemma \ref{5.3Lemma}. Finally, AI was instructed to find the polynomials $p_1,...,p_4$  mentioned after Lemma \ref{5.3Lemma} and to compute the Weyl family associated with these polynomials (this is needed to apply \cite[Theorem A]{hernandez2025multipleWeylRec}). AI was also used to assist with proofreading and grammar checks across the manuscript, with all final edits reviewed by the authors.}

\section{$\Delta_m^*$ sets, A-$\Delta_m^*$ sets, and Diophantine approximations}
In this section we obtain the following generalization of \cite[Theorem 1.4]{BerZel_JCTA_iteratedDifferences2021} to polynomials in many variables.  For any real number $r$, we let $\|r\|$ denote the distance from $r$ to the closest integer. In other words, $\|r\|:=\inf_{a\in\Z}|r-a|$.  
\begin{thm}\label{1.thm:Diophantine}
    Let $\ell,d\in\N$ and let $v\in\R[x_1,...,x_d]$. The following statements are equivalent:
    \begin{enumerate}[(i)]
        \item  There is a polynomial $w\in \Q[x_1,...,x_d]$ with $w(\vec 0)\in \Z$ and the property that $v-w$ is an odd polynomial of degree at most $2\ell-1$. 
        \item For every $\epsilon>0$, the set  
    $
\mathcal R(v,\epsilon):=\{\vec n\in\Z^d\,|\,\|v(\vec n)\|<\epsilon\}
    $
is $\Delta_\ell^*$. 
\item For every $\epsilon>0$, the set  
    $
\mathcal R(v,\epsilon)
    $
is A-$\Delta_\ell^*$. 
    \end{enumerate}
\end{thm}
Since the implication (ii)$\implies$(iii) in Theorem \ref{1.thm:Diophantine} is trivial, all that needs to be shown is that (i)$\implies$(ii) and (iii)$\implies$(i) hold. Our proofs of these implications will make use of iterated limits of the form 
\begin{equation}\label{1.eq:iteratedLimits}
\lim_{k_1\rightarrow\infty}\cdots\lim_{k_{2^\ell}\rightarrow\infty}x_{k_1,...,k_{2^\ell}},
\end{equation}
where all limits are assumed to  exist. To keep notation simple, we will write 
$
\lim_{k_{2^\ell}>\cdots>k_1\rightarrow\infty}x_{k_1,...,k_{2^\ell}}
$
instead of \eqref{1.eq:iteratedLimits}. We remark that the implications (i)$\implies$(ii) and (iii)$\implies$(i) in Theorem \ref{1.thm:Diophantine} are  needed for the proof of Theorem \ref{0.MainResult}.
\subsection{ The proof of (i)$\implies$(ii) in Theorem \ref{1.thm:Diophantine}}
Let $v\in\R[x_1,...,x_d]$ be such that for some $w\in\Q[x_1,...,x_d]$ with $w(\vec 0)\in\Z$ one has that $p=v-w$ is an odd polynomial of degree at most $2\ell-1$. Fix $\epsilon>0$. Since for any $r,s\in\R$, $\|r+s\|\leq \|r\|+\|s\|$, one has that 
$$
\mathcal R(p,\frac{\epsilon}{2})\cap \mathcal R(w,\frac{\epsilon}{2})\subseteq\mathcal R(v,\epsilon).
$$
So, because $\Delta_\ell^*$ sets have the finite intersection property and any set containing a $\Delta_\ell^*$ set is again $\Delta_\ell^*$, the implication (i)$\implies$(ii) in Theorem \ref{1.thm:Diophantine} is a consequence of the following two lemmas. 
\begin{lem}[Cf. Lemma 5.2 in \cite{BerZel_JCTA_iteratedDifferences2021}]\label{1.lem:Rational}
    Let $w\in\Q[x_1,...,x_d]$ be such that $w(\vec 0)\in \Z$. The set 
    $
\{\vec n\in\Z^d\,|\,w(\vec n)\in \Z\}
    $
    is $\Delta_1^*$. In particular, for every $\ell\in\N$ and every $\epsilon>0$, the set $\mathcal R(w,\epsilon)$ is $\Delta_\ell^*$.
\end{lem}
\begin{proof}
    Let $\epsilon>0$ and let $(\vec n_k)_{k\in\N}$ be an unbounded sequence in $\Z^d$. Ramsey's theorem implies that for every $M\in\N$, one can find a subsequence $(\vec m_k)_{k\in\N}$ of $(\vec n_k)_{k\in\N}$ with the property that for any $i<j$, $\vec m_j-\vec m_i\in M\Z^d$. We are done.  
\end{proof}
\begin{lem}[Cf. Theorem 3.2 in \cite{BerZel_JCTA_iteratedDifferences2021}]\label{1.thm:DiophantineResult}
    Let $\ell\in\N$ and let $p\in \R[x_1,...,x_d]$ be an odd polynomial of total degree at most $2\ell-1$. For every $\epsilon>0$, the set
    $
\mathcal R(p,\epsilon)
    $
    is $\Delta_\ell^*$.
\end{lem}
\begin{proof}
 Consider an unbounded  sequence $(\vec n_k)_{k\in\N}$ in $\Z^d$. It suffices to show that for every $\epsilon>0$ there are $k_1<\cdots<k_{2^{\ell}}$ such that 
  $\partial(\vec n_{k_1},...,\vec n_{k_{2^\ell}})\in\mathcal R(p,\epsilon)$.
 We proceed by induction on 
 $\ell\in\N$. When $\ell=1$, one has that $\deg p\leq1$ and, so, the pigeonhole principle implies that one can find $i<j$ such that $\vec n_j-\vec n_i\in \mathcal R(p,\epsilon)$. Fix $\ell>1$ and assume that for every odd $q\in\R[x_1,...,x_d]$ with total degree at most $2\ell-3$ and every $\epsilon>0$, the set $\mathcal R(q,\epsilon)$ is $\Delta_{\ell-1}^*$. We claim that  to check that for every $\epsilon>0$, the set  $\mathcal R(p,\epsilon)$ is $\Delta_\ell^*$, it suffices to show that for any $\epsilon>0$ and any  monomial of the form  
 \begin{equation}\label{2.eq:TypicalMonomial}
 m(x_1,...,x_d)=\alpha\prod_{t=1}^dx_t^{j_t}
 \end{equation}
 with  $\sum_{t=1}^dj_t=2\ell-1$ and $\alpha\in\R\setminus\{0\}$,   the set $\mathcal R(m,\epsilon)$ is $\Delta_\ell^*$. Indeed, write $p=\sum_{j=1}^Tm_j+q$ where each of $m_1,...,m_T$ is a monomial of the form \eqref{2.eq:TypicalMonomial} with degree $2\ell-1$ and $q$ is an odd polynomial of degree at most $2\ell-3$. Observe that by the triangle inequality 
 $$\bigcap_{j=1}^T\mathcal R(m_j,\frac{\epsilon}{2T})\cap \mathcal R(q,\epsilon/2)\subseteq \mathcal R(p,\epsilon).$$
 Since the inductive hypothesis implies that $\mathcal R(q,\epsilon/2)$
 is $\Delta_{\ell-1}^*$ and our assumption that each $\mathcal{R}(m_j,\frac{\epsilon}{2T})$ is $\Delta_\ell^*$, the result follows by noting that every $\Delta_{\ell-1}^*$ set is $\Delta_\ell^*$ and that $\Delta_\ell^*$ sets have the finite intersection property.\\
We now check that for any $\epsilon>0$ and $m$  as defined in \eqref{2.eq:TypicalMonomial}, the set $\mathcal R(m,\epsilon)$ is $\Delta_\ell^*$. Let $\vec n_k=(n_{k,1},...,n_{k,d})$ for each $k\in\N$ and notice that for any $k_1<\cdots<k_{2^\ell}$, 
\begin{multline*}
m(\partial(\vec n_{k_1},...,\vec n_{k_{2^\ell}}))=\alpha\prod_{t=1}^d\left(\partial(n_{k_{2^{\ell-1}+1},t},..., n_{k_{2^{\ell}},t})-\partial( n_{k_1,t},...,n_{k_{2^{\ell-1}},t})\right)^{j_t}\\
=\alpha\sum_{s_1=0}^{j_1}\cdots\sum_{s_d=0}^{j_d}\prod_{t=1}^d\binom{j_t}{s_t}(-1)^{s_t}\partial(n_{k_{2^{\ell-1}+1},t},..., n_{k_{2^{\ell}},t})^{j_t-s_t}\partial( n_{k_1,t},..., n_{k_{2^{\ell-1}},t})^{s_t}
\end{multline*}
Passing to a subsequence of $(\vec n_k)_{k\in\N}$, if needed, we obtain by a standard diagonalization argument that all limits in the following expression exist for each $(s_1,...,s_d)\in\prod_{t=1}^d\{0,...,j_t\}$:
\begin{equation}\label{1.eq:LowerDegree}
\lim_{k_{2^\ell}>\cdots>k_{1}\rightarrow\infty}\alpha\prod_{t=1}^d\binom{j_t}{s_t}(-1)^{s_t}\partial(n_{k_{2^{\ell-1}+1},t},..., n_{k_{2^{\ell}},t})^{j_t-s_t}\partial( n_{k_1,t},..., n_{k_{2^{\ell-1}},t})^{s_t}\mod 1.
\end{equation}
When $(s_1,...,s_d)\not\in\{(0,...,0),(j_1,...,j_d)\}$, one has that either $\sum_{t=1}^d(j_t-s_t)$ or $\sum_{t=1}^ds_t$ is odd and less than $2\ell-1$. Thus,  in this case,  the inductive hypothesis yields that \eqref{1.eq:LowerDegree} equals $0\mod 1$. Noting that when $(s_1,...,s_d)=(0,...,0)$, 
\begin{multline*}
\alpha\prod_{t=1}^d\binom{j_t}{s_t}(-1)^{s_t}\partial(n_{k_{2^{\ell-1}+1},t},..., n_{k_{2^{\ell}},t})^{j_t-s_t}\partial(n_{k_1,t},..., n_{k_{2^{\ell-1}},t})^{s_t}\\
=\alpha\prod_{t=1}^d\partial(n_{k_{2^{\ell-1}+1},t},..., n_{k_{2^{\ell}},t})^{j_t}=m(\partial(\vec n_{k_{2^{\ell-1}+1}},..., \vec n_{k_{2^{\ell}}}))
\end{multline*}
and when $(s_1,...,s_d)=(j_1,...,j_d)$, 
$$
\alpha\prod_{t=1}^d\binom{j_t}{s_t}(-1)^{s_t}\partial(n_{k_{2^{\ell-1}+1},t},..., n_{k_{2^{\ell}},t})^{j_t-s_t}\partial(n_{k_1,t},..., n_{k_{2^{\ell-1}},t})^{s_t}=-m(\partial(\vec n_{k_1},..., \vec n_{k_{2^{\ell-1}}})),
$$
we obtain
\begin{multline*}
    \lim_{k_{2^\ell}>\cdots>k_1\rightarrow\infty}m(\partial(\vec n_{k_1},...,\vec n_{k_{2^\ell}}))
    \equiv \lim_{k_{2^\ell}>\cdots>k_1\rightarrow\infty}(m(\partial(\vec n_{k_{2^{\ell-1}+1}},..., \vec n_{k_{2^{\ell}}}))-m(\partial(\vec n_{k_1},..., \vec n_{k_{2^{\ell-1}}})))\\
    \equiv  \lim_{k_{2^\ell}>\cdots>k_{2^{\ell-1}+1}\rightarrow\infty}m(\partial(\vec n_{k_{2^{\ell-1}+1}},..., \vec n_{k_{2^{\ell}}}))- \lim_{k_{2^{\ell-1}}>\cdots>k_1\rightarrow\infty}m(\partial(\vec n_{k_{1}},..., \vec n_{k_{2^{\ell-1}}}))
    \equiv 0\mod 1.
\end{multline*}
We are done. 
\end{proof}
\subsection{The proof of (iii)$\implies$(i) in Theorem \ref{1.thm:Diophantine}}
We prove the contrapositive of (iii)$\implies$(i) in Theorem \ref{1.thm:Diophantine}. It suffices to consider  the following two cases:\\
\textbf{Case 1}: One of the even terms of $v$ has an irrational coefficient or $v(\vec 0)\not\in\Z$.\\
\textbf{Case 2}: There is a $w\in\mathbb{Q}[x_1,...,x_d]$ with $w(\vec 0)\in \Z$ for which $v-w$ is an odd polynomial with only irrational coefficients and degree greater than $2\ell-1$.\\
The following lemma is needed for our proof.
\begin{lem}\label{1.lem:AvoidDenssityZero}
   Let $d,h\in\N$ and 
    let  $E_k,F\subseteq \Z^d$, $k\in\N$, be such that $d^*(F)=0$, and for every $k\in\N$, $d^*(E_k)>0$. There exists a sequence $(\vec n_k)_{k\in\N}=((n_{k,1},...,n_{k,d}))_{k\in\N}$ with $\vec n_k\in E_k$ for each $k\in\N$  and the properties that for each $t\in\{1,...,d\}$, $\lim_{k\rightarrow\infty}|n_{k,t}|=\infty$ and 
    $
\{\partial(\vec n_{k_1},...,\vec n_{k_{2^h}})\,|\,k_1<\cdots<k_{2^h}\}\cap F=\emptyset
    $
\end{lem}
\begin{proof}
   We provide the proof for $h\geq 2$. Similar ideas can be used to prove the case $h=1$ which we omit in order to avoid some rather trivial notational clarifications.\\  
    Let $\vec n_k\in E_k$, $k\in\{1,...,2^h-1\}$ be arbitrary. We will pick $\vec n_t$, $t\geq 2^h$, inductively on $t$. 
    The key observation is that for any $\vec a_1,...,\vec a_{2^h}\in \Z^d$, 
    $$\partial(\vec a_1,...,\vec a_{2^h})=\vec a_{2^h}-\vec a_{2^h-1}-\sum_{s=0}^{h-2}\partial(\vec a_{2^{h}-2^{h-s}+1},...,\vec a_{2^{h}-2^{h-s-1}}).$$
Set now $t=2^h$ and note  that
$$d^*(E_t)=d^*\left(E_t\setminus (F+\vec n_{2^h-1}+\sum_{s=0}^{h-2}\partial(\vec n_{2^{h}-2^{h-s}+1},...,\vec n_{2^{h}-2^{h-s-1}}))\right).$$
Thus, we can find a 
$$\vec n_{2^h} \in E_t\setminus \left(\{(a_1,...,a_d)\in\Z^d\,|\,\exists j\in\{1,...,d\},\,|a_j|\leq 2^h\}\cup (F+\vec n_{2^h-1}+\sum_{s=0}^{h-2}\partial(\vec n_{2^{h}-2^{h-s}+1},...,\vec n_{2^{h}-2^{h-s-1}}))\right)$$ 
and, so, $\partial(\vec n_{1},...,\vec n_{2^h})\not\in F$.\\
Suppose now that $t>2^h$ and that we have picked $\vec n_{k}\in E_k$, $k\in\{2^h,...,t-1\}$, with the properties that for each $k\in \{2^h,...,t-1\}$, every component of  $\vec n_k$ has absolute value greater than $k$ and for any $1\leq k_1<\cdots<k_{2^h}\leq t-1$, 
$\partial(\vec n_{k_1},...,\vec n_{k_{2^h}})\not\in F$. Noting that 
$$d^*(E_t)=d^*\left(E_t\setminus \bigcup_{1\leq k_1<\cdots<k_{2^h-1}\leq t-1}(F+\vec n_{k_{2^h-1}}+\sum_{s=0}^{h-2}\partial(\vec n_{k_{2^{h}-2^{h-s}+1}},...,\vec n_{k_{2^{h}-2^{h-s-1}}}))\right),$$
one sees that there is a $\vec n_t\in E_t\setminus\{(a_1,...,a_d)\in\Z^d\,|\,\exists j\in\{1,...,d\},\,|a_j|\leq t\}$ with the property that for any $1\leq k_1<\cdots<k_{2^h-1}\leq t-1$,  $\partial(\vec n_{k_1},...,\vec n_{k_{2^h-1}},\vec n_t)\not\in F$, which completes the proof. 
\end{proof}
Let $f\in\R[x_1,...,x_d]$ be the unique even polynomial with the property that $g:=v-f$ is odd and pick rationally independent real numbers $\alpha_0,...,\alpha_r$  (with $\alpha_0\in \Q$) with the property that for some polynomials $p_0,...,p_r\in\Z[x_1,...,x_d]$, 
\begin{equation}\label{1.eq:DecompositionOfv}
v(x_1,...,x_d)=\sum_{s=0}^r\alpha_sp_s(x_1,...,x_d).
\end{equation}
Notice that the linear independence of $\alpha_0,...,\alpha_r$ implies that $\max_{1\leq j\leq r}\deg p_j\leq \deg v$.
\subsubsection{The proof of (iii)$\implies$(i) in Case 1.}  It suffices to show that for any  $F\subseteq \Z^d$ with $d^*(F)=0$ and any  $h\in\N$ there is an unbounded sequence $(\vec m_k^{(h)})_{k\in\N}$ in $\Z^d$  with the properties that for every $k_1<\cdots<k_{2^h}$,  
\begin{equation}\label{1.eq:EvenFailureClaim}
\text{$\partial(\vec m_{k_1}^{(h)},...,\vec m_{k_{2^h}}^{(h)})\not\in F$ and }\lim_{k_{2^h}>\cdots>k_1\rightarrow\infty} f(\partial(\vec m_{k_1}^{(h)},...,\vec m_{k_{2^h}}^{(h)}))\equiv\gamma\mod 1,
\end{equation}
where $\gamma=1/2$ if there is an $s\in\{1,...,r\}$ with $p_s(\vec x)+p_s(-\vec x)$ non-constant and  $\gamma=f(\vec 0)$ otherwise (note that in the latter case $\gamma\not \equiv 0 \mod 1$).\\
Indeed, let $L\in\N$ be such that $2L-1\geq \deg v$ and let $F\subseteq \Z^d$ with $d^*(F)=0$ be arbitrary. By Lemma \ref{1.thm:DiophantineResult} and formula \eqref{1.eq:EvenFailureClaim}, one sees that  a subsequence of $(\vec m_k^{(L)})_{k\in\N}$ has the property that for any $k_1<\cdots<k_{2^L}$,
$$
\partial(\vec m_{k_1}^{(L)},...,\vec m_{k_{2^L}}^{(L)})\not\in \mathcal R(f,\|\gamma\|/2)\cup F\text{ and }\partial(\vec m_{k_1}^{(L)},...,\vec m_{k_{2^L}}^{(L)})\in\mathcal R(g,\|\gamma\|/4)
$$
which, since $v=f+g$, implies that $\partial(\vec m_{k_1}^{(L)},...,\vec m_{k_{2^L}}^{(L)})\not\in \mathcal R(v,\|\gamma\|/4)\cup F$. Thus,  $\mathcal R(v,\|\gamma\|/4)$ is not A-$\Delta_L^*$ (and since we can take $L\geq \ell$, it is not A-$\Delta_\ell^*$). \\
To prove formula \eqref{1.eq:EvenFailureClaim} we need the following lemma.
\begin{lem}\label{1.lem:EvenException}
    Let $\alpha,\beta\in\R$ be such that $\alpha$ is irrational, let  
    $\ell,d,T\in\N$, let $j_1,...,j_d\in\N\cup\{0\}$ be such that $\sum_{t=1}^d j_t=2T$, 
    and let   $(\vec n_k)_{k\in\N}=(n_{k,1},...,n_{k,d})_{k\in\N}$ be a sequence in $\Z^d$ with the property that 
    for any non-zero $(i_1,...,i_d)\in \prod_{t=1}^d\{0,...,j_t\}$,
\begin{equation}\label{1.eq:EvenFailureCondition}
\lim_{k\rightarrow\infty}\prod_{t=1}^dn_{k,t}^{i_t}\alpha\equiv \begin{cases}
    0\mod 1,\text{ if }\sum_{t=1}^di_t<2T,\\
    \beta\mod 1,\text{ if }(i_1,...,i_d)=(j_1,...,j_d).
    \end{cases}
\end{equation}
Then, one can find a subsequence $(\vec m_k)_{k\in\N}=(m_{k,1},...,m_{k,d})_{k\in\N}$ of $(\vec n_k)_{k\in\N}$ with the property that  for any non-zero $(i_1,...,i_d)\in \prod_{t=1}^d\{0,...,j_t\}$,
\begin{equation}
\lim_{k_{2^\ell}>\cdots>k_1\rightarrow\infty} \prod_{t=1}^d(\partial(m_{k_1,t},...,m_{k_{2^\ell},t}))^{i_t}\alpha \equiv \begin{cases}
    0\mod 1,\text{ if }\sum_{t=1}^di_t<2T,\\
    2^\ell\beta\mod 1,\text{ if }(i_1,...,i_d)=(j_1,...,j_d).
    \end{cases}
\end{equation}
\end{lem}
\begin{proof}
   Pick $\vec a_j=(a_{j,1},...,a_{j,d})\in\Z^d$, $j\in\{1,...,2^\ell\}$, and let $\xi_1,...,\xi_{2^\ell}\in\{-1,1\}$ be such that  $\sum_{j=1}^{2^\ell}\xi_j\vec a_j=\partial(\vec a_1,...,\vec a_{2^\ell})$. The key observation is that the polynomial
    $
\prod_{t=1}^d(\partial(a_{1,t},...,a_{2^\ell,t}))^{i_t}
    $
    has the form 
    $$\sum_{s=1}^{2^\ell}\prod_{t=1}^d (\xi_sa_{s,t})^{i_t}+p(\vec a_1,...,\vec a_{2^\ell})$$
    where $p$ is a polynomial with the property that for any $j\in\{1,...,2^\ell\}$, its degree with respect to the variables $a_{j,1},...,a_{j,d}$ is strictly less than $\sum_{t=1}^di_t$. The result now follows from \eqref{1.eq:EvenFailureCondition} by computing the relevant iterated limits. We leave the details to the reader.
\end{proof}
We next prove formula  \eqref{1.eq:EvenFailureClaim} for a fixed $h\in\N$. 
  By Weyl's equidistribution theorem \cite[Theorem 19]{weyl1916Mod1}, for any $T\in\N$, any $t\in\{1,...,2T\}$, any non-negative integers $i_1,...,i_d$ with $i_1+\cdots+i_d=t$, any $s\in\{1,...,r\}$, and any $\beta_{s,i_1,...,i_d}\in\R$, the set 
$$
\bigcap_{s=1}^r\bigcap_{t=1
}^{2T}\bigcap_{i_1+\cdots+i_d=t} \{(n_1,...,n_d)\in\Z^d\,|\,\|\prod_{j=1}^dn_j^{i_j}\alpha_s-\beta_{s,i_1,...,i_d}\|<\epsilon\}
$$
has positive density and, so, positive upper Banach density. So, if $p_s(\vec x)+p_s(-\vec x)$  is non-constant for some $s\in\{1,...,r\}$, Lemma \ref{1.lem:AvoidDenssityZero}, Lemma \ref{1.lem:EvenException}, and  equation \eqref{1.eq:DecompositionOfv} yield the existence of a sequence $(\vec m_k^{(h)})_{k\in\N}$ in $\Z^d$  with $\partial(\vec m_{k_1}^{(h)},...,\vec m_{k_{2^h}}^{(h)})\not\in F$ for every $k_1<\cdots<k_{2^h}$ and the property that  
$$
\lim_{k_{2^h}>\cdots>k_1\rightarrow\infty} \sum_{s=1}^r \alpha_s\frac{p_s(\partial(\vec m_{k_1}^{(h)},...,\vec m_{k_{2^h}}^{(h)}))+p_s(-\partial(\vec m_{k_1}^{(h)},...,\vec m_{k_{2^h}}^{(h)}))}{2}
\equiv \frac{1}{2}-\alpha_0 p_0(\vec 0)\mod 1.
$$
Passing to a subsequence of $(\vec m_k^{(h)})_{k\in\N}$, if needed, we see that, by Lemma \ref{1.lem:Rational},
$$
\lim_{k_{2^h}>\cdots>k_1\rightarrow\infty}  \alpha_0\frac{p_0(\partial(\vec m_{k_1}^{(h)},...,\vec m_{k_{2^h}}^{(h)}))+p_0(-\partial(\vec m_{k_1}^{(h)},...,\vec m_{k_{2^h}}^{(h)}))}{2}
\equiv \alpha_0 p_0(\vec 0)\mod 1.
$$ 
Thus, in this case,   \eqref{1.eq:EvenFailureClaim} follows from the formula  $f(\vec x)=\sum_{s=0}^r\alpha_s\frac{p_s(\vec x)+p_s(-\vec x)}{2}$.\\
Suppose now that $p_s(\vec x)+p_s(-\vec x)$ is constant for each $s\in\{1,...,r\}$.  By Lemmas \ref{1.lem:Rational} and \ref{1.lem:AvoidDenssityZero}, we can find a sequence $(\vec m_k^{(h)})_{k\in\N}$ in $\Z^d$  with $\partial(\vec m_{k_1}^{(h)},...,\vec m_{k_{2^h}}^{(h)})\not\in F$ for every $k_1<\cdots<k_{2^h}$ and the property that  
$$
\lim_{k_{2^h}>\cdots>k_1\rightarrow\infty} \sum_{s=0}^r \alpha_s\frac{p_s(\partial(\vec m_{k_1}^{(h)},...,\vec m_{k_{2^h}}^{(h)}))+p_s(-\partial(\vec m_{k_1}^{(h)},...,\vec m_{k_{2^h}}^{(h)}))}{2}
\equiv\sum_{s=0}^r \alpha_sp_s(\vec 0)\equiv f(\vec 0)\mod 1,
$$
completing the proof of \eqref{1.eq:EvenFailureClaim}.
\subsubsection{The proof of (iii)$\implies$(i) in Case 2}
We need the following lemma.
\begin{lem}[Cf. Lemma 4.2 in \cite{BerZel_JCTA_iteratedDifferences2021}]\label{1.lem:LargeLLemma}
    Let $(\vec n_k)_{k\in\N}=((n_{k,1},...,n_{k,d}))_{k\in\N}$ be a sequence in $\Z^d$, let $\ell\in\N$, and let $\gamma_0,...,\gamma_\ell\in\R$ be such that for each $j\in\{1,...,\ell\}$, any $\tau,t\in\{1,...,d\}$, and any $n\in\N$,
    \begin{equation}\label{1.eq:LinearSeqGoToZero}
\lim_{k\rightarrow\infty}n_{k,t}\frac{\gamma_j}{(2\ell+1)!2^n}\equiv 0 \mod 1
\text{ and } 
\lim_{k\rightarrow\infty}n_{k,t}n_{k,\tau}\frac{\gamma_j}{(2\ell+1)!2^n} \equiv -\frac{\gamma_{j-1}}{2^{j-1}(2\ell+1)!\binom{2j+1}{2}2^n} \mod 1.
    \end{equation}
Suppose that $\lim_{k\rightarrow\infty}n_{k,t}\frac{\gamma_0}{(2\ell+1)!2^n}\mod 1$ exists for each $t\in\{1,...,d\}$ and each $n\in\N$. Then, there is a subsequence $(\vec m_k)_{k\in\N}$ of $(\vec n_k)_{k\in\N}$ such that for any non-negative integers $j_1,...,j_d$ with $\sum_{t=1}^dj_t=2\ell+1$, 
\begin{equation}\label{1.eq:FinalLimit}
\lim_{k_{2^\ell}>\cdots>k_1\rightarrow\infty}\prod_{t=1}^d(\partial( m_{k_1,t},..., m_{k_{2^\ell},t})^{j_t})\gamma_\ell\equiv \sum_{t=1}^dj_t\lim_{k\rightarrow\infty}n_{k,t}\frac{\gamma_0}{2\ell+1}\mod 1.
\end{equation}
\end{lem}
\begin{proof}
   By repeatedly passing, if needed, to subsequences of $(\vec n_k)_{k\in\N}$ we can assume without loss of generality  that all the limits in the coming arguments exist. We proceed by induction on $\ell\in\N$.\\
    When $\ell=1$, Lemma \ref{1.thm:DiophantineResult} and the conditions in \eqref{1.eq:LinearSeqGoToZero} imply that  
    \begin{multline}
        \lim_{k_2>k_1\rightarrow\infty}\prod_{t=1}^d(\partial(n_{k_1,t}, n_{k_{2},t}))^{j_t}\gamma_\ell
        \equiv \lim_{k_2>k_1\rightarrow\infty}\sum_{s_1=0}^{j_1}\cdots\sum_{s_d=0}^{j_d}\underbrace{\prod_{t=1}^d\binom{j_t}{s_t}(-1)^{s_t}n_{k_2,t}^{j_t-s_t} n_{k_1,t}^{s_t}\gamma_\ell}_{\text{The terms with }\sum s_t=0,3\text{ cancel each other.}}\\
        \equiv \lim_{k_2>k_1\rightarrow\infty}\left(\sum_{\substack{s_1+\cdots+s_d=2\\s_i\leq j_i\text{ for all }i}}\underbrace{\prod_{t=1}^d\binom{j_t}{s_t}(-1)^{s_t}n_{k_2,t}^{j_t-s_t} n_{k_1,t}^{s_t}\gamma_\ell}_{j_t-s_t=1\text{ for exactly one }t\text{ and }0\text{ for any other }t.}+\sum_{\substack{s_1+\cdots+s_d=1\\s_i\leq j_i\text{ for all }i}}\prod_{t=1}^d\binom{j_t}{s_t}(-1)^{s_t}n_{k_2,t}^{j_t-s_t} n_{k_1,t}^{s_t}\gamma_\ell\right)\\
        \equiv 0+\lim_{k_1\rightarrow\infty}\sum_{\substack{s_1+\cdots+s_d=1\\s_i\leq j_i\text{ for all }i}}\prod_{t=1}^d\binom{j_t}{s_t} n_{k_1,t}^{s_t}\frac{\gamma_0}{3}\equiv \sum_{t=1}^d j_t\lim_{k\rightarrow\infty}n_{k,t}\frac{\gamma_0}{3}\mod 1.
    \end{multline}
    Fix now $\ell>1$ and suppose that \eqref{1.eq:FinalLimit} holds for $\ell'<\ell$. For each $j\in\{0,...,\ell-1\}$, let $\beta_j=\frac{(2j+3)(2j+2)}{2^{\ell-1-j}(2\ell+1)2\ell}\gamma_{j+1}$ (so, in particular, $\beta_{\ell-1}=\gamma_\ell$). Note that for any $j\in\{1,...,\ell-1\}$, any $\tau,t\in\{1,...,d\}$, and any $n\in\N$, 
    $$
\lim_{k\rightarrow\infty}n_{k,t}\frac{\beta_j}{(2\ell-1)!2^n}\equiv \lim_{k\rightarrow\infty}n_{k,t}\frac{(2j+3)(2j+2)}{(2\ell+1)!2^{n+\ell-1-j}}\gamma_{j+1}\equiv 0\mod 1
    $$
and
\begin{equation*}
\lim_{k\rightarrow\infty}\frac{n_{k,t}n_{k,\tau}\beta_j}{(2\ell-1)!2^n}\equiv \lim_{k\rightarrow\infty}\frac{n_{k,t}n_{k,\tau}(2j+3)(2j+2)}{(2\ell+1)!2^{n+\ell-1-j}}\gamma_{j+1}
\equiv\frac{-\gamma_j}{(2\ell+1)!2^{n+\ell-2}}\equiv\frac{-\beta_{j-1}}{2^{j-1}(2\ell-1)!\binom{2j+1}{2}2^n}\hspace{-1em}\mod 1,
\end{equation*}
Thus, $\beta_0,...,\beta_{\ell-1}$ satisfy the hypothesis of Lemma \ref{1.lem:LargeLLemma} along the sequence $(\vec n_k)_{k\in\N}$.    
By applying the inductive hypothesis  to $\beta_0,....,\beta_{\ell-1}$, we obtain, 
    \begingroup
    \allowdisplaybreaks
    \begin{multline}\label{1.eq1}
        \lim_{k_{2^\ell}>\cdots>k_1\rightarrow\infty}\prod_{t=1}^d\left(\partial(n_{k_{2^{\ell-1}+1},t},..., n_{k_{2^{\ell}},t})-\partial( n_{k_1,t},...,n_{k_{2^{\ell-1}},t})\right)^{j_t}\gamma_\ell\mod 1\\
 \equiv       \lim_{k_{2^\ell}>\cdots >k_1\rightarrow\infty}\sum_{s_1=0}^{j_1}\cdots\sum_{s_d=0}^{j_d}\prod_{t=1}^d\binom{j_t}{s_t}(-1)^{s_t}\underbrace{\partial(n_{k_{2^{\ell-1}+1},t},..., n_{k_{2^{\ell}},t})^{j_t-s_t}\partial( n_{k_1,t},..., n_{k_{2^{\ell-1}},t})^{s_t}}_{\substack{\text{The terms with }\sum s_t=0,2\ell+1\text{ cancel each other. Lemma \ref{1.thm:DiophantineResult}}\\ \text{ forces the other terms with }\sum s_t\neq 2,2\ell-1\text{ to vanish.}}}\gamma_\ell\\
        \equiv\lim_{k_{2^\ell}>\cdots >k_1\rightarrow\infty}\sum_{\substack{s_1+\cdots+s_d=2\\s_i\leq j_i\text{ for all }i}}\prod_{t=1}^d\binom{j_t}{s_t}(-1)^{s_t}\underbrace{\partial(n_{k_{2^{\ell-1}+1},t},..., n_{k_{2^{\ell}},t})^{j_t-s_t}}_{\sum(j_t-s_t)=2\ell-1,\text{ so  apply }\eqref{1.eq:FinalLimit}\text{ to  }\beta_{\ell-1}=\gamma_\ell.}\partial( n_{k_1,t},..., n_{k_{2^{\ell-1}},t})^{s_t}\gamma_\ell\\
        +\lim_{k_{2^\ell}>\cdots >k_1\rightarrow\infty}\sum_{\substack{s_1+\cdots+s_d=2\ell-1\\s_i\leq j_i\text{ for all }i}}\prod_{t=1}^d\binom{j_t}{s_t}(-1)^{s_t}\partial(n_{k_{2^{\ell-1}+1},t},..., n_{k_{2^{\ell}},t})^{j_t-s_t}\partial( n_{k_1,t},..., n_{k_{2^{\ell-1}},t})^{s_t}\gamma_\ell\\     
        \equiv \lim_{k_{2^\ell}>\cdots >k_1\rightarrow\infty}\sum_{\substack{s_1+\cdots+s_d=2\ell-1\\s_i\leq j_i\text{ for all }i}}\prod_{t=1}^d\binom{j_t}{s_t}(-1)^{s_t}\underbrace{\partial(n_{k_{2^{\ell-1}+1},t},..., n_{k_{2^{\ell}},t})^{j_t-s_t}}_{\text{Apply \eqref{1.eq:LinearSeqGoToZero} to the }2^{2\ell-2}\text{ summands.}}\partial( n_{k_1,t},..., n_{k_{2^{\ell-1}},t})^{s_t}\gamma_\ell\\
        \equiv \lim_{k_{2^{\ell-1}}>\cdots >k_1\rightarrow\infty}\sum_{\substack{s_1+\cdots+s_d=2\ell-1\\s_i\leq j_i\text{ for all }i}}\prod_{t=1}^d\binom{j_t}{s_t}\partial( n_{k_1,t},..., n_{k_{2^{\ell-1}},t})^{s_t}\frac{2\gamma_{\ell-1}}{(2\ell+1)2\ell}\mod 1
        .
    \end{multline}
\endgroup
Note now that the real numbers $\frac{2\gamma_{\ell-1}}{(2\ell+1)2\ell},...,\frac{2\gamma_{0}}{(2\ell+1)2\ell}$
satisfy the conditions  in \eqref{1.eq:LinearSeqGoToZero}. Thus, by the inductive hypothesis and the fact that, for each $r\in\{1,...,d\}$ with $j_r\neq 0$,  
$$\sum_{\substack{s_1+\cdots+s_d=2\ell-1,\,s_r\neq 0,\\\\s_i\leq j_i\text{ for all }i}}\binom{j_r-1}{s_r-1}\prod_{t\neq r}\binom{j_t}{s_t}=\binom{2\ell}{2\ell-2}=\binom{2\ell}{2},$$
the last expression in \eqref{1.eq1} becomes 
\begin{multline*}
\sum_{\substack{s_1+\cdots+s_d=2\ell-1,\\s_i\leq j_i\text{ for all }i}}\prod_{t=1}^d\binom{j_t}{s_t}\sum_{r=1}^d\lim_{k\rightarrow\infty}\frac{2\gamma_{0}s_rn_{k,r}}{(2\ell+1)2\ell(2\ell-1)}
\equiv
\sum_{r=1}^d\sum_{\substack{s_1+\cdots+s_d=2\ell-1,\\s_i\leq j_i\text{ for all }i}}\prod_{t=1}^d\binom{j_t}{s_t}\lim_{k\rightarrow\infty}\frac{2\gamma_{0}s_rn_{k,r}}{(2\ell+1)2\ell(2\ell-1)}
\\
\equiv \sum_{r=1}^d\sum_{\substack{s_1+\cdots+s_d=2\ell-1,\,s_r\neq 0,\\\\s_i\leq j_i\text{ for all }i}}\binom{j_r-1}{s_r-1}\prod_{t\neq r}\binom{j_t}{s_t}\lim_{k\rightarrow\infty}\frac{2\gamma_{0}n_{k,r}j_r}{(2\ell+1)2\ell(2\ell-1)}\\
\equiv\sum_{r=1}^d\binom{2\ell}{2}\lim_{k\rightarrow\infty}\frac{2\gamma_{0}n_{k,r}j_r}{(2\ell+1)2\ell(2\ell-1)}\equiv\sum_{r=1}^d\lim_{k\rightarrow\infty}\frac{\gamma_0n_{k,r}j_r}{2\ell+1}\mod 1,
\end{multline*}
completing the proof.
\end{proof}
We are now in position to  prove  that under the assumptions of Case 2 one can find an $\epsilon>0$ and an $L>\ell$ for which the set $\mathcal R(v,\epsilon)$ is not A-$\Delta_{L-1}^*$.
By  Lemma \ref{1.lem:Rational}, it suffices to show that this is the case when $v$ satisfies   formula \eqref{1.eq:DecompositionOfv} with $p_0=0$ and $p_1,...,p_r$  odd with $\deg p_1=2L-1=\max_{1\leq j\leq r}\deg p_j$ (notice that the conditions in Case 2 imply that $L>\ell$). Furthermore, 
by Lemma \ref{1.thm:DiophantineResult} we can further assume that for each $s\in\{1,...,r\}$, $p_s$ is a sum of monomials each of which has degree $2L-1$. So, we can assume that there are integers $a_s^{(s_1,...,s_d)}$, $s\in\{1,...,r\}$ and $s_1+\cdots+s_d=2L-1$, such that 
$$
v(x_1,...,x_d)=\sum_{s=1}^r\alpha_sp_s(x_1,...,x_d)\text{ where for each  }s,\,\,p_s(x_1,...,x_d)=\sum_{s_1+\cdots+s_d=2L-1}a_s^{(s_1,...,s_d)}x_1^{s_1}\cdots x_d^{s_d}.
$$
Pick $(M_1,...,M_d)\in\N^d$ such that the integer  $c:={\sum_{s_1+\cdots+s_d=2L-1}a_1^{(s_1,...,s_d)}\prod_{r=1}^dM_r^{s_r}}$ does not equal zero and let $M:=(M_{i,j})_{i,j=1}^d$ be a $d\times d$ matrix with $M_{i,j}=M_i$ when $i=j$ and $M_{i,j}=0$ otherwise. 
Let $F\subseteq \Z^d$ be such that $d^*(F)=0$ and
let $1,\gamma_{L-1,s},...,\gamma_{0,s}$, $s\in\{1,...,r\}$, be a collection of $rL+1$ $\Q$-linearly independent real numbers with the property that for each $s\in\{1,...,r\}$, $\gamma_{L-1,s}=\alpha_s$. 
By combining Weyl's equidistribution theorem with Lemma \ref{1.lem:AvoidDenssityZero}, one can find an unbounded sequence $\vec n_k:=(n_{k,1},...,n_{k,d})$, $k\in\N$,  in $\Z^d$ with the properties that (1) 
 for any $k_1<\cdots<k_{2^{L-1}}$, 
$M\partial(\vec n_{k_1},...,\vec n_{k_{2^{L-1}}})\not\in F$,  (2) for every $s\in\{1,...,r\}$, every $t\in\{1,...,d\}$, and every $n\in\N$, $\lim_{k\rightarrow\infty}n_{k,t}\frac{\gamma_{0,s}}{(2L-1)!2^n}\equiv \frac{1}{2^{n+1}(2L-1)!c}\mod 1$ if $s=1$ and $\lim_{k\rightarrow\infty}n_{k,t}\frac{\gamma_{0,s}}{(2L-1)!2^n}\equiv 0\mod 1$ otherwise, and (3) for each $s\in\{1,...,r\}$, $(\vec n_k)$ and $\gamma_{L-1,s},...,\gamma_{0,s}$ satisfy the hypothesis of Lemma \ref{1.lem:LargeLLemma}. By formula \eqref{1.eq:FinalLimit}, there is a subsequence $\vec m_k=(m_{k,1},...,m_{k,d})$, $k\in\N$,  of $(\vec n_k)_{k\in\N}$ such that, 
\begin{multline*}
\lim_{k_{2^{L-1}}>\cdots>k_{1}\rightarrow\infty} \sum_{s=1}^r\alpha_sp_s( M\partial(\vec m_{k_1},...,\vec m_{k_{2^{L-1}}}))
\equiv\sum_{\substack{s_1+\cdots+s_d=2L-1,\\s\in\{1,...,r\}}}a_s^{(s_1,...,s_d)}\prod_{t=1}^dM_t^{s_t}\sum_{\tau=1}^d\lim_{k\rightarrow\infty}m_{k,\tau}\frac{\gamma_{0,s}s_\tau}{2L-1}\\ 
\equiv \sum_{s_1+\cdots+s_d=2L-1}a_1^{(s_1,...,s_d)}\prod_{t=1}^dM_t^{s_t}\sum_{\tau=1}^ds_\tau\frac{1}{2(2L-1)c}\equiv \frac{1}{2}\mod 1.
\end{multline*}
Thus, for every $\epsilon\in (0,1/2)$, the set  $\mathcal R(v,\epsilon)$ is not A-$\Delta_{L-1}^*$ (and, so, since $\ell<L$, it cannot be A-$\Delta_\ell^*$).  This completes the proof   of (iii)$\implies$(i) in  Theorem \ref{1.thm:Diophantine}.
\section{The proof of (i)$\implies$(ii) in Theorem \ref{0.MainResult}}
In this section we prove the implication (i)$\implies$(ii) in Theorem \ref{0.MainResult}. As we explain below, this implication follows from  Lemma \ref{1.thm:DiophantineResult} and Theorem \ref{2.MainInput} below. 
Given $\ell\in\N$ and polynomials $p_1,...,p_\ell\in\Z[x_1,...,x_d]$, we say that a set $R\subseteq \Z^d$ is \textit{stable for $(p_1,...,p_\ell)$-Diophantine approximations} if for any $E\subseteq \Z^d$ with $d^*(E)=0$, any $\epsilon>0$,  any $t\in\N$, and any $\alpha_1,...,\alpha_t\in\R$,
\begin{equation}
    R\cap \bigcap_{j=1}^\ell\bigcap_{s=1}^t\{\vec n\in\Z^d\,|\,\|p_j(\vec n)\alpha_s\|<\epsilon\}\setminus E\neq \emptyset.
\end{equation}
\begin{thm}\label{2.MainInput}
    Let $d,\ell\in\N$, let $p_1,...,p_\ell\in\Z[x_1,...,x_d]$ be  $\Q$-linearly independent polynomials, and let $R\subseteq \Z^d$ be stable for $(p_1,...,p_\ell)$-Diophantine approximations. 
    For any probability space $(X,\mathcal A,\mu)$, any invertible and commuting $\mu$-preserving transformations $T_1,...,T_\ell$, any $A\in\mathcal A$, and any $\epsilon>0$,  one has 
    \begin{equation}
        R\cap \{\vec n\in\Z^d\,|\,\mu(A\cap T_1^{-p_1(\vec n)}A\cap \cdots\cap T_\ell^{-p_\ell(\vec n)}A)>\mu^{\ell+1}(A)-\epsilon\}\neq\emptyset.
    \end{equation}
\end{thm}
\begin{proof}
  The proof of \cref{2.MainInput} is a straightforward adaptation of the implication (i)$\implies$(ii) of Theorem 1.16 in  \cite{BerZel-NiceRecurrence} (which in turn follows from the results in \cite{FraKuJoinErgForIndependentPolys}). We leave the details to the reader.
\end{proof}
\begin{proof}[Proof of (i)$\implies$(ii) in Theorem \ref{0.MainResult}]
Let $d,\ell,M\in\N$, let $p_1,...,p_\ell\in\Z[x_1,...,x_d]$ be $\Q$-linearly independent, odd polynomials with degree at most $2M-1$. Fix a probability space $(X,\mathcal A,\mu)$, invertible and commuting $\mu$-preserving transformations $T_1,...,T_\ell$, a set $A\in\mathcal A$, and $\epsilon>0$. We will show that the set 
$$
R_\epsilon^{p_1,...,p_\ell}(A):=\{\vec n\in\Z^d\,|\,\mu(A\cap T_1^{-p_1(\vec n)}A\cap \cdots\cap T_\ell^{-p_\ell(\vec n)}A)>\mu^{\ell+1}(A)-\epsilon\}
$$
is A-$\Delta_M^*$.\\
Let $\mathcal S_M$ denote the class of subsets  $D\subseteq \Z^d$ with the property that for every A-$\Delta_M^*$ set $E\subseteq \Z^d$, $E\cap D\neq \emptyset$.
Observe that if a subset $E\subseteq \Z^d$ is such that  for every $D\in\mathcal S_M$, $E\cap D\neq \emptyset$, then $E$ must be an A-$\Delta_M^*$ set (if not, the set $C:=\Z^d\setminus E$ belongs to $\mathcal S_M$ since for each $F\subseteq \Z^d$ with $d^*(F)=0$, the set $C\setminus F=\Z^d\setminus(E\cup F)$ contains a $\Delta_M$ set \cite[Cf. Proposition 2.1]{1997AlomRecurrenceInTopDyn}).
Thus, in order to prove that $R_\epsilon^{p_1,...,p_\ell}(A)$ is A-$\Delta_M^*$, it suffices to show that $R_\epsilon^{p_1,...,p_\ell}(A)\cap D\neq \emptyset$ for every $D\in\mathcal S_M$. In view of Theorem \ref{2.MainInput}, it suffices to show that for any given $D\in\mathcal S_M$, $D$ is stable for $(p_1,...,p_\ell)$-Diophantine approximations. By Lemma \ref{1.thm:DiophantineResult}, it is enough to show that for every $F\subseteq \Z^d$ with $d^*(F)=0$, $D\setminus F$ contains a $\Delta_M$ set. To check this, notice that
 if this is not the case, we would have that $\Z^d\setminus D$ is A-$\Delta_M^*$. We are done.  
\end{proof}
\section{The proof of (iii)$\implies$(i) in  \cref{0.MainResult}}
In this section we complete the proof of Theorem \ref{0.MainResult}. Observe that because the implication
(ii)$\implies$(iii) is trivial and  since (i)$\implies$(ii) was proved in the previous section, it remains to show that (iii)$\implies$(i) holds. Fix $d,\ell,M\in\N$ and non-constant polynomials $p_1,...,p_\ell\in\Z[x_1,...,x_d]$. Assume that (i) does not hold. We will treat separately each of the following three cases: (1) at least one of $p_1,...,p_\ell$ is not odd, (2) each of $p_1,...,p_\ell$ is odd but one of these polynomials has degree greater than $2M-1$, and (3) $p_1,...,p_\ell$ are $\Q$-linearly dependent odd  polynomials with degree at most $2M-1$. For each of these cases we will find a set of the form 
$$
R_{>0}^{p_1,...,p_\ell}(A):=\{\vec n\in\Z^d\,|\,\mu(A\cap T_1^{-p_1(\vec n)}A\cap \cdots\cap T_\ell^{- p_\ell(\vec n)}A)>0\}
$$
which is not A-$\Delta_M^*$. 
\subsection{One of $p_1,...,p_\ell$ fails to be odd}
Let  $T_\alpha:\mathbb T\rightarrow\mathbb T$ denote an irrational rotation in the torus. It will be convenient to view $T_\alpha$ as the Lebesgue preserving transformation $T_\alpha:[0,1)\rightarrow [0,1)$ given by $T_\alpha x=x+\alpha\mod 1$. We set $\mathcal A=\text{Borel}([0,1))$ and let $\lambda$ denote the Lebesgue measure on $[0,1)$.   Let $j\in\{1,...,\ell\}$ be such that $p_{j}$ is not an odd polynomial. By the implication (iii)$\implies$(i) in Theorem \ref{1.thm:Diophantine}, one can find an $\epsilon\in (0,1/4)$ with the property that the set $\mathcal R(\alpha p_{j}, \epsilon)$ is not A-$\Delta_M^*$. Let $A=(-\epsilon/2,\epsilon/2)$. Note that 
\begin{equation*}
R_{>0}^{p_1,...,p_\ell}(A,T_\alpha)=\{\vec n\in\Z^d\,|\,\lambda(A\cap T_\alpha^{-p_1(\vec n)}A\cap \cdots\cap T_\alpha^{-p_\ell(\vec n)}A)>0\}
\subseteq\bigcap_{k=1}^\ell \mathcal R(\alpha p_k,\epsilon)\subseteq\mathcal R(\alpha p_{j}, \epsilon) ,
\end{equation*}
so, $R_{>0}^{p_1,...,p_\ell}(A, T_\alpha)$ is not A-$\Delta_M^*$.
\subsection{Each of $p_1,...,p_\ell$ is odd but $\deg(p_1)>2M-1$}
Suppose now that each of $p_1,...,p_\ell$ is odd but that, without loss of generality, $\deg(p_1)>2M-1$. Invoking (iii)$\implies$(i) in Theorem \ref{1.thm:Diophantine} we can once again find an $\epsilon\in(0,1/4)$  for which the set $\mathcal R(\alpha p_1,\epsilon)$ is not A-$\Delta_M^*$. Let $([0,1),\mathcal A,\lambda)$ and $T_\alpha$ be as in Subsection 4.1 and set $B=(-\epsilon/2,\epsilon/2)$. Since 
$$
R_{>0}^{p_1,...,p_\ell}(B,T_\alpha)=
\{\vec n\in\Z^d\,|\,\lambda(B\cap T_\alpha^{-p_1(\vec n)}B\cap \cdots\cap T_\alpha^{-p_\ell(\vec n)}B)>0\}\subseteq \mathcal R(\alpha p_1,\epsilon),$$
we conclude that  $R_{>0}^{p_1,...,p_\ell}(B,T_\alpha)$ is not A-$\Delta_M^*$.
\subsection{$p_1,...,p_\ell$ are $\Q$-linearly dependent odd polynomials of degree at most $2M-1$}
Suppose now that $p_1,...,p_\ell$ are odd, have degree at most $2M-1$, and are $\Q$-linearly dependent (so, in particular, $\ell>1$). It suffices to prove the following result.
\begin{thm}\label{9.Thm:EmptyIntersections}
    Let $d,\ell\in\N$, $\ell>1$,  and let $p_1,...,p_\ell\in\Z[x_1,...,x_d]$ be non constant odd polynomials. Suppose that $p_1,...,p_\ell$ are $\Q$-linearly dependent. Then, there exist an ergodic invertible probability preserving system $(X,\mathcal A,\mu,T)$,  a set $A\in\mathcal A$ with $\mu(A)>0$, and a non-zero $(a_1,...,a_\ell)\in\Z^\ell$ with the property that for every $m\in\N$, 
    $$\{\vec n\in\Z^d\,|\,\mu(A\cap T^{-a_1p_1(\vec n)}A\cap \cdots\cap T^{-a_\ell p_\ell(\vec n)}A)>0\}$$
    fails to be A-$\Delta_m^*$.
\end{thm}
\begin{rem}
Theorem \ref{9.Thm:EmptyIntersections} can be seen as a generalization of the following result of Furstenberg \cite[pp. 177-178]{FBook}: There exists an ergodic system $(X,\mathcal A,\mu,T)$ and  a set $A\in\mathcal A$ with $\mu(A)>0$ for which the set
$$
R_{>0}^{n,2n}(A, T):=\{n\in\Z\,|\,\mu(A\cap T^{-n}A\cap T^{-2n}A)>0\}
$$
is not $\Delta_1^*$. As a matter of fact, the proof of 
\cite[Theorem 6.18]{BerHindQuotientSets} shows that for each $\ell\in\N$ one can find a set of the form $R_{>0}^{n,2n}(A,T)$ which is not $\Delta_m^*$ for $m\leq \ell$.
\end{rem}
\begin{proof}[Proof of Theorem \ref{9.Thm:EmptyIntersections}]
Since $p_1,...,p_\ell$ are $\Q$-linearly dependent, we can find a non-zero  $(a_1,...,a_\ell)\in\Z^\ell$ 
for which
    $a_1p_1+\cdots+a_\ell p_\ell= 0$. 
Note that if the conclusion of Theorem \ref{9.Thm:EmptyIntersections} holds for a subfamily of $p_1,...,p_\ell$, it holds for $p_1,...,p_\ell$ and, so,    without loss of generality, we will assume that $a_j\neq 0$ for each $j\in\{1,...,\ell\}$.\\
Now let $\alpha$ be an irrational number and let $T:\mathbb T^2\rightarrow \mathbb T^2$ be defined by $T(x,y)=(x+\alpha, y+x)\mod 1$. It is a classical fact that  $T$ preserves the Lebesgue measure $\mu$  on $[0,1)^2$ and is ergodic.
For each $j\in\{1,...,\ell\}$, we set $T_{j}=T^{a_j}$. Clearly,  $T_{1},...,T_{\ell}$ are ergodic, $\mu$-preserving commuting transformations.\\
Pick $\epsilon\in(0,1/4)$  and let 
     $A=\{(x,y)\in [0,1)^2\,|\,\|(x,y)\|<\frac{\epsilon}{2\ell}\},$
     where $\|(x,y)\|=\sqrt{\|x\|^2+\|y\|^2}$ (Recall that for a real number $r$, $\|r\|$ denotes the distance to the closest integer. So, for $(x,y)\in\R^2$, $\|(x,y)\|$ is the distance from $(x,y)$ to the closest point of the lattice $\Z^2$). 
Notice that for every $(x,y)\in [0,1)^2$ and every $n\in \Z$, 
     $T^{n}(x,y)=(x+n\alpha,y+nx+\frac{n(n-1)}{2}\alpha)\mod 1$.
     Thus,  if 
     $(x,y)\in A\cap T_{1}^{-p_1(\vec n)}A\cap\cdots\cap T_{\ell}^{-p_\ell(\vec n)}A,$
      our choice of $(a_1,...,a_\ell)$ implies  
     that 
\begin{multline}\label{9.FurstExampleSmallUpperBound}
     \|\sum_{j=1}^\ell a_j^2p_j^2(\vec n)\frac{\alpha}{2}\|=\|\sum_{j=1}^\ell(a_jp_j(\vec n)x+\frac{a_jp_j(\vec n)(a_jp_j(\vec n)-1)}{2}\alpha)\|\\
     \leq \sum_{j=1}^\ell (\|y\|+\|y+a_jp_j(\vec n)x+\frac{a_jp_j(\vec n)(a_jp_j(\vec n)-1)}{2}\alpha\|)\leq \sum_{j=1}^\ell(\|(x,y)\|+\|T_{j}^{p_j(\vec n)}(x,y)\|)<\epsilon.
     \end{multline}
    Because $\sum_{j=1}^\ell a_j^2p_j^2(\vec x)\frac{\alpha}{2}$ is an even polynomial with zero constant term and at least one irrational coefficient, formula \eqref{1.eq:EvenFailureClaim}  implies that 
       for  any $F\subseteq \Z^d$ with $d^*(F)=0$,
       the set 
     $$\{\vec n\in\Z^d\,|\,\|\sum_{j=1}^\ell a_j^2p_j^2(\vec n)\frac{\alpha}{2}\|>\epsilon\}\setminus F$$
     contains a $\Delta_m$ set. So, since $\|\sum_{j=1}^\ell a_j^2p_j^2(\vec n)\frac{\alpha}{2}\|>\epsilon$ contradicts  \eqref{9.FurstExampleSmallUpperBound}, 
     the set 
     $$
\{\vec n\in\Z^d\,|\,\mu(A\cap T_1^{-p_1(\vec n)}A\cap \cdots\cap T_\ell^{-p_\ell(\vec n)}A)>0\}$$
     fails to be A-$\Delta_m^*$ for each $m\in\N$. We are done. 
\end{proof}

\section{The proof of Theorem \ref{0.thm:CombinatorialMultipleRec}}
The implication (i)$\implies$(ii) in Theorem \ref{0.thm:CombinatorialMultipleRec} follows from Theorem \ref{0.MainResult} and Furstenberg's correspondence principle as presented in \cite[Proposition 7.2]{berMcCuIPPolySzemeredi}. The implications (ii)$\implies$(iii) and, when $\ell\leq 3$, (iii)$\implies$(iv) in Theorem \ref{0.thm:CombinatorialMultipleRec} are trivial. The proof of (iii)$\implies$(i) in Theorem \ref{0.thm:CombinatorialMultipleRec} will follow from the counterexamples constructed in Section 4 while the proof of (iv)$\implies$(i) in Theorem \ref{0.thm:CombinatorialMultipleRec} will need a refined form of 
Theorem \ref{9.Thm:EmptyIntersections} which we prove in Subsection 5.2. Our proofs of the implications (iii)$\implies$(i) and (iv)$\implies$(i) make use of  the following consequence of the intersectivity lemma \cite[Lemma 5.10]{bergelson2006combinatorialSurvey}. 
A sequence $(\Phi_N)_{N\in\N}$ of non-empty, finite subsets of $\Z^D$, $D\in\N$, is called a F{\o}lner sequence if for every $\vec n\in\Z^D$ one has 
$$
\limsup_{N\rightarrow\infty} \frac{|\Phi_N\triangle(\Phi_N-\vec n)|}{|\Phi_N|}=0.
$$
For any $E\subseteq \Z^D$, the upper density of $E$ along $(\Phi_N)_{N\in\N}$ is defined by 
$$
\overline d_{(\Phi_N)}(E):=\limsup_{N\rightarrow\infty} \frac{|E\cap \Phi_N|}{|\Phi_N|}.
$$
\begin{lem}\label{9.InverseViaIntersectivity}
    Let $D\in\N$, let $(X,\mathcal A,\mu)$ be a probability space, and let $T_1,...,T_D:X\rightarrow X$ be invertible and commuting $\mu$-preserving transformations. For $\vec n=(n_1,...,n_D)\in\Z^D$, let $$T_{\vec n}:=T_1^{n_1}\cdots T_D^{n_D}.$$
    Then, for every $A\in\mathcal A$ with $\mu(A)>0$ and every F{\o}lner sequence  $(\Phi_N)_{N\in\N}$ in $\Z^D$ there is a set $E\subseteq \Z^D$ with $\overline d_{(\Phi_N)}(E)\geq\mu(A)$ such that for any $k\in\N$ and any $\vec n_1,...,\vec n_k\in\Z^D$, if 
    \begin{equation}\label{3.eq:ZeroIntrsection}
\mu\left(A\cap T_{\vec n_1}A\cap\cdots\cap T_{\vec n_k}A\right)=0,
    \end{equation}
    then 
    $
E\cap(E-\vec n_1)\cap\cdots\cap (E-\vec n_k)=\emptyset.
    $
\end{lem}
\begin{proof}[Proof of Lemma \ref{9.InverseViaIntersectivity}]
   By a special case of  Lemma 5.10 in  \cite{bergelson2006combinatorialSurvey}, there exists a set $E\subseteq \Z^D$ with $\overline d_{(\Phi_N)}(E)\geq\mu(A)$ such that for any $L\in\N$ and any $\vec m_1,...,\vec m_{L}\in E$,
     $\mu(T_{\vec m_1}A\cap \cdots\cap T_{\vec m_{L}}A)>0.$\\
     Suppose that \eqref{3.eq:ZeroIntrsection} is satisfied by the $D$-tuples  $\vec n_1,...,\vec n_k\in\Z^D$.
    Noting that there cannot be an $\vec m\in E$ with $\vec m+\vec n_t\in E$ for each $t\in\{1,...,k\}$ (this would imply
    $$\mu(A\cap\bigcap_{t=1}^k T_{\vec n_t}A)=\mu(T_{\vec m}A\cap\bigcap_{t=1}^kT_{\vec m+\vec n_t}A)>0,$$
    which contradicts \eqref{3.eq:ZeroIntrsection}),
    we see that $E\cap \bigcap_{t=1}^k (E-\vec n_t)=\emptyset$.
\end{proof}
\subsection{The proof of (iii)$\implies$(i) in 
Theorem \ref{0.thm:CombinatorialMultipleRec}}
We will prove the contrapositive of (iii)$\implies$(i). By Lemma \ref{9.InverseViaIntersectivity}, it is enough to show that for any given non-constant polynomials $p_1,...,p_\ell\in\Z[x_1,...,x_d]$  which fail to either  (1) all be odd, or (2) $\Q$-linearly independent, or (3) have largest degree at most $2M-1$, one can find an invertible probability measure preserving system $(X,\mathcal A,\mu,T)$, a set $A\in\mathcal A$ with $\mu(A)>0$, and non-zero integers $v_1,...,v_\ell\in\Z$ for which the set 
$$\{\vec n\in\Z^d\,|\,\mu(A\cap T^{-v_1p_1(\vec n)}A\cap \cdots\cap T^{-v_\ell p_\ell(\vec n)}A)>0\}$$
fails to be A-$\Delta_M^*$. Noting that the constructions in Subsections 4.1-4.3 provide such counterexamples, the result follows.\hfill $\qed$.
\subsection{The proof of (iv)$\implies$(i) in Theorem  \ref{0.thm:CombinatorialMultipleRec}}
We will prove the contrapositive of (iv)$\implies$(i). Notice that the constructions in Subsections 4.1 and 4.2 already provide the necessary  counterexamples for the cases when $p_1,...,p_\ell$ are not all odd or have degree greater than $2M-1$. Thus, the contrapositive of (iv)$\implies$(i) follows from the following two results.
\begin{thm}[Cf. Theorem \ref{9.Thm:EmptyIntersections}]\label{5.thm:SingleTExtension}
    Let $d,\ell\in\N$ and let $p_1,...,p_\ell\in\Z[x_1,...,x_d]$ be non-zero odd polynomials. Suppose that $p_1,...,p_\ell$ are essentially distinct (i.e. for $i\neq j$, $p_j-p_i$ is non-constant) and that one can find non-zero integers $a_1,...,a_\ell$ with the property that the least $r\in\N$ for which 
    \begin{equation}
        a_1p_1^r(\vec x)+\cdots+a_\ell p_\ell^r(\vec x)\neq0
    \end{equation}
    is even. Then, there exists an ergodic invertible probability preserving system $(X,\mathcal A,\mu, T)$ and an $A\in\mathcal A$ with $\mu(A)>0$ for which the set 
$$
\{\vec n\in\Z^d\,|\,\mu(A\cap T^{-p_1(\vec n)}A\cap \cdots\cap T^{-p_\ell(\vec n)}A)>0\}
$$
is not A-$\Delta_m^*$ for each $m\in\N$. As a matter of fact, one can take $X=\mathbb T^r$ (which we identify with $[0,1)^r$), $\mathcal A=\text{Borel}(X)$, $\mu$ to be the Lebesgue measure on $[0,1)^r$ and $T:X\rightarrow X$ to be the map 
$$T(x_1,...,x_r)=(x_1+\alpha,x_2+x_1,...,x_r+x_{r-1})\mod 1,$$
where $\alpha$ is an arbitrary irrational number.   
\end{thm}
\begin{proof}
    For each $\vec x:=(x_1,...,x_r)\in \R^r$, we  set $\|\vec x\|=\sqrt{\sum_{j=1}^r\|x_j\|^2}$ (i.e.  $\|\vec x\|$ denotes the distance from $\vec x$  to the closest point of the lattice $\Z^r$). Note  that for any $n\in\Z$, 
    $$
T^n(x_1,...,x_r)=\left(x_1+n\alpha,x_2+\binom{n}{1}x_1+\binom{n}{2}\alpha,...,x_r+\sum_{s=1}^{r-1}\binom{n}{s}x_{r-s}+\binom{n}{r}\alpha\right) \mod 1,
    $$
where $\binom{n}{s}=\frac{n(n-1)\cdots(n-s+1)}{s!}$. Thus, our choice of $r$ and $a_1,...,a_\ell$ implies that for any $\vec n\in\Z^d$ and any $\vec x=(x_1,...,x_r)\in X$, 
\begin{multline}
     \|\sum_{j=1}^\ell a_jp_j^r(\vec n)\frac{\alpha}{r!}\|=\|\sum_{s=1}^{r-1}\underbrace{\left( \sum_{j=1}^\ell a_j\binom{p_j(\vec n)}{s}x_{r-s}\right)}_{=0}+\sum_{j=1}^\ell a_j\binom{p_j(\vec n)}{r}\alpha\|\\
    \leq \sum_{j=1}^\ell |a_j|\| x_r\|+
    \sum_{j=1}^\ell |a_j|\|x_r+\sum_{s=1}^{r-1}\binom{p_j(\vec n)}{s}x_{r-s}+\binom{p_j(\vec n)}{r}\alpha\|
    \leq \sum_{j=1}^\ell|a_j|(\|\vec x\|+\|T^{p_j(\vec n)}\vec x\|).
     \end{multline}
    Since $r$ is even, one can adapt the argument used in the proof of Theorem \ref{9.Thm:EmptyIntersections} to obtain the desired result.  
\end{proof}
\begin{lem}\label{5.3Lemma}
Let $\ell\leq 3$ and let $p_1,...,p_\ell\in\Z[x_1,...,x_d]$ be non-constant, essentially distinct, $\Q$-linearly dependent odd polynomials. There exists a non-zero  $(a_1,...,a_\ell)\in\Z^\ell$ such that 
$
a_1p_1+\cdots+a_\ell p_\ell=0 
$
but $a_1p_1^2+\cdots+a_\ell p_\ell^2\neq 0$.
\end{lem}
\begin{proof}
    If $\ell=2$, our hypothesis implies that $p_1=-\frac{a_2}{a_1}p_2$ and, so, $p_1^2=\frac{a_2^2}{a_1^2}p_2^2$. Since $p_1$ and $p_2$ are essentially distinct, $a_2/a_1\neq -1$. Furthermore, if we had 
    $p_1^2=-\frac{a_2}{a_1}p_2^2$, the equality $p_1^2=\frac{a_2^2}{a_1^2}p_2^2$ and the fact that $p_2$ is non-constant would imply that $a_2/a_1(1+a_2/a_1)=0$. Thus, since $a_2/a_1\neq -1$, this would yield $a_2/a_1=0$, a contradiction.\\
    When $\ell=3$, we deduce from the relation $a_1p_1+a_2p_2+a_3p_3=0$, that 
    $
-p_3=\frac{a_1}{a_3}p_1+\frac{a_2}{a_3}p_2.
    $
Thus, after dividing by $p_2^2$, the equation
$
a_1p_1^2+a_2p_2^2+a_3p_3^2=0
$
becomes
\begin{equation}\label{5.eq:LinearDependence}
(a_1+\frac{a_1^2}{a_3})\frac{p_1^2}{p_2^2}+2\frac{a_1a_2}{a_3}\frac{p_1}{p_2}
+(a_2+\frac{a_2^2}{a_3})=0.
\end{equation}
If any two of $p_1,p_2,p_3$ are $\Q$-linearly dependent, the result follows from the case $\ell=2$. If no two of $p_1,p_2,p_3$ are $\Q$-linearly dependent, the fact that the only elements of $\Q(x_1,...,x_d)$ algebraic over $\Q$ are precisely the elements of $\Q$ (see, for example, \cite[Theorem 11.3.4]{2003CohnBasicAlgebra}) it follows that 
\eqref{5.eq:LinearDependence} cannot hold. We are done.
\end{proof}
We remark that  Theorem \ref{5.thm:SingleTExtension}  cannot be applied to arbitrary families of $\Q$-linearly dependent  polynomials $p_1,...,p_\ell\in\Z[x_1,...,x_d]$ when $\ell>3$. To see this, consider the family of polynomials 
 $$p_1(x)=-x^3,\,p_2(x)=x+x^3,\,p_3(x)=x^3+x^5,\,p_4(x)=x+x^3+x^5.$$
We claim that for any $a_1,...,a_4\in\Z$ with $a_1p_1+\cdots+a_4p_4=0$ and  at least one of $a_1,...,a_4$ different from zero, one has that  $a_1p_1^2+\cdots+a_4p_4^2=0$ but $a_1p_1^3(x)+\cdots+a_4p_4^3(x)$ is a non-zero multiple of $3x^7(x^2+1)^2\neq0$. Indeed, if $a_1p_1+\cdots+a_4p_4=0$, the linear independence of $p_1,p_2,p_3$ forces the vector $(a_1,a_2,a_3,a_4)$ to be a multiple of $(1,1,1,-1)$. A simple computation shows that $p_1^2+p_2^2+p_3^2-p_4^2=0$ and $p_1^3+p_2^3+p_3^3-p_4^3=-3x^7(x^2+1)^2$, proving the claim.\\
Furthermore, by employing \cite[Theorem A]{hernandez2025multipleWeylRec}, one can show that for any Weyl system\footnote{ A Weyl system $(X,\mathcal A,\mu,T)$, as defined in \cite{2007BLLComplexityWeyl},   is an ergodic system where $X$ is a compact abelian Lie group (meaning that $X$ is the product of a finite dimensional torus with a finite abelian group), $\mathcal A=\text{Borel}(X)$, and $T$ is a unipotent affine transformation (i.e. $T(x)=a\cdot U(x)$, where $a\in X$ and $U$ is a group automorphism of $X$ whose restriction to the connected component of the identity in $X$ is a unipotent matrix).} 
$(X,\mathcal A,\mu,T)$ and any $A\in\mathcal A$ with $\mu(A)>0$, the set  
$
R_{>0}^{p_1,...,p_4}(A,T)=\{ n\in\Z\,|\,\mu(A\cap T^{-p_1(n)}A\cap \cdots\cap T^{-p_4(n)}A)>0\}
$
is $\Delta_6^*$. Thus, no simple modifications to the constructions used in the proofs of Theorems \ref{9.Thm:EmptyIntersections} and \ref{5.thm:SingleTExtension} can be used to find a set of the form $R_{>0}^{p_1,...,p_4}(A,T)$ which fails to be $\Delta_m^*$ for each $m\in\N$  (let alone A-$\Delta_m^*$). We refer the reader to \cite{2007BLLComplexityWeyl} for further discussion on Weyl systems and polynomial multiple recurrence. \\

The preceding discussion motivates the following question concerning sets of positive polynomial recurrence. Notice that Theorem \ref{5.thm:SingleTExtension} and Lemma \ref{5.3Lemma} deal with the cases when $\ell\leq 3$.
\begin{question}
Is there an $\ell\geq 4$ and  non-constant, $\Q$-linearly dependent and essentially distinct  odd polynomials $p_1,...,p_{\ell}\in\Z[x]$ with the property that for  every invertible probability preserving system $(X,\mathcal A,\mu,T)$  and every set $A\in\mathcal A$ with $\mu(A)>0$, the set  $R_{>0}^{p_1,...,p_\ell}(A,T)$ is A-$\Delta_m^*$ for sufficiently large   $m\in\N$? 
\end{question}
 \bibliography{Bib.bib}

@book {1997AlomRecurrenceInTopDyn,
    AUTHOR = {Akin, E.},
     TITLE = {Recurrence in topological dynamics, {F}urstenberg families and {E}llis actions},
    SERIES = {The University Series in Mathematics},
 PUBLISHER = {Plenum Press, New York},
      YEAR = {1997},
     PAGES = {x+265},
}

@article{bergelson2006combinatorialSurvey,
  title={Combinatorial and Diophantine applications of ergodic theory},
  author={Bergelson, V.},
  journal={Handbook of dynamical systems},
  volume={1B},
  pages={745--869},
  year={2006},
  note={with appendices by A. Leibman and A. Quas}
}

@article{BFM,
  title={{IP}-Sets and Polynomial Recurrence},
  author={Bergelson, V. and Furstenberg, H. and McCutcheon, R.},
  journal={Ergodic Theory and Dynamical Systems},
  volume={16},
  number={5},
  pages={963--974},
  year={1996},
  publisher={Cambridge University Press}
}

@article{BerHindQuotientSets,
  title={Quotient sets and density recurrent sets},
  author={Bergelson, V. and Hindman, N.},
  journal={Transactions of the American Mathematical Society},
  volume={364},
  number={9},
  pages={4495--4531},
  year={2012}
}

@article{AlmostIPBerLeib,
  title={Sets of large values of correlation functions for polynomial cubic configurations},
  author={Bergelson, V. and Leibman, A.},
  journal={Ergodic Theory and Dynamical Systems},
  volume={38},
  number={2},
  pages={499--522},
  year={2018},
  publisher={Cambridge University Press}
}

@article {2007BLLComplexityWeyl,
    AUTHOR = {Bergelson, V. and Leibman, A. and Lesigne, E.},
     TITLE = {Complexities of finite families of polynomials, {W}eyl
              systems, and constructions in combinatorial number theory},
  JOURNAL = {Journal d'Analyse Math\'ematique},
    VOLUME = {103},
      YEAR = {2007},
     PAGES = {47--92},
}

@article{berMcCuIPPolySzemeredi,
  title={An ergodic {I}{P} polynomial {S}zemer{\'e}di theorem},
  author={Bergelson, V. and McCutcheon, R.},
  journal={Memoirs of the American Mathematical Society},
  volume={146},
  number={695},
  year={2000},
  note={106 pp.},
  publisher={American Mathematical Society}
}

@article {BHMDiophantineVIP2005,
    AUTHOR = {Bergelson, V. and H{\aa}land Knutson, I. and
              McCutcheon, R.},
     TITLE = {Simultaneous {D}iophantine approximation and {VIP} systems},
   JOURNAL = {Acta Arithmetica},
    VOLUME = {116},
      YEAR = {2005},
    NUMBER = {1},
     PAGES = {13--23},
}

@book {2003CohnBasicAlgebra,
    AUTHOR = {Cohn, P. M.},
     TITLE = {Basic algebra. Groups, rings and fields},
 PUBLISHER = {Springer-Verlag London, Ltd., London},
      YEAR = {2003},
     PAGES = {xii+465},
      ISBN = {1-85233-587-4},
}

@inproceedings{FMZ2026MixingParreau,
title={Multipliers and Disjointness from Mixing},
author={Farhangi, S. and 
 Moreira, J. and
Zelada, R.},
year={2026},
  booktitle={Perspectives on Ergodic Theory and Its Interactions: In Honor of Vitaly Bergelson},
  publisher={ Birkh{\"a}user},
note={To appear. https://arxiv.org/abs/2604.12915}
}

@article {FilipowUnifiedApproach2026,
    AUTHOR = {Filip\'ow, R. and Kowitz, K. and Kwela, A.},
     TITLE = {A unified approach to {H}indman, {R}amsey, and van der
              {W}aerden spaces},
   JOURNAL = {The Journal of Symbolic Logic},
    VOLUME = {91},
      YEAR = {2026},
    NUMBER = {1},
     PAGES = {420--472},
}

@article{FLW2006kButNotK+1,
  author  = {Frantzikinakis, N. and Lesigne, E. and
             Wierdl, M.},
  title   = {Sets of {$k$}-recurrence but not {$(k+1)$}-recurrence},
  journal = {Annales de l'Institut Fourier},
  volume  = {56},
  number  = {4},
  pages   = {839--849},
  year    = {2006},
}

@article{FraKuJoinErgForIndependentPolys,
    AUTHOR = {Frantzikinakis, N. and Kuca, B.},
     TITLE = {Joint ergodicity for commuting transformations and
              applications to polynomial sequences},
   JOURNAL = {Inventiones Mathematicae},
    VOLUME = {239},
      YEAR = {2025},
    NUMBER = {2},
     PAGES = {621--706},
}

@article {FurWeiss1988Diophantine,
    AUTHOR = {Furstenberg, H. and Weiss, B.},
     TITLE = {Simultaneous {D}iophantine approximation and {IP}-sets},
  JOURNAL = {Acta Arithmetica},
    VOLUME = {49},
      YEAR = {1988},
    NUMBER = {4},
     PAGES = {413--426},
}

@book{FBook,
   title={Recurrence in ergodic theory and combinatorial number theory},
  author={Furstenberg, H.},
  year={1981},
  publisher={Princeton University Press},
  pages={xi+203}
}

@article{FKIPSzemerediLong,
  title={An ergodic {S}zemer{\'e}di theorem for {I}{P}-systems and combinatorial theory},
  author={Furstenberg, H. and Katznelson, Y.},
  journal={Journal d'Analyse Math{\'e}matique},
  volume={45},
  pages={117--168},
  year={1985},
  publisher={Springer}
}

@article{hernandez2025multipleWeylRec,
  title={Multiple Polynomial Recurrence in {W}eyl Systems},
  author={Hern{\'a}ndez, F.},
  journal={https://arxiv.org/pdf/2504.19899},
  year={2025},
}

@article{hindman2002image,
  title={Image partition regular matrices--bounded solutions and preservation of largeness},
  author={Hindman, N. and Leader, I. and Strauss, D.},
  journal={Discrete Mathematics},
  volume={242},
  number={1-3},
  pages={115--144},
  year={2002},
  publisher={Elsevier}
}

@article{KSZ2026rigidity,
  author= {Kousek, I. and Saavedra-Araya, V. and Zelada, R.},
  title         = {Rigidity sequences with dense orbits},
  year          = {2026},
  journal= {https://arxiv.org/abs/2612.15459v1},
  notes={27 pages},
}

@article{sucheston1959sequences,
  title={On sequences of events of which the probabilities admit a positive lower limit},
  author={Sucheston, L.},
  journal={Journal of the London Mathematical Society},
  volume={34},
  pages={386--394},
  year={1959}
}

@article{weyl1916Mod1,
  title={{\"U}ber die {G}leichverteilung von {Z}ahlen mod. {E}ins},
  author={Weyl, H.},
  journal={Mathematische Annalen},
  volume={77},
  number={3},
  pages={313--352},
  year={1916},
  publisher={Springer}
}

@article{BerZel_JCTA_iteratedDifferences2021,
  title={Iterated differences sets, {D}iophantine approximations and applications},
  author={Bergelson, V. and Zelada, R.},
  journal={Journal of Combinatorial Theory, Series A},
  volume={184},
  year={2021},
  Note={Paper No. 105520, 51 pp},
}

@article{BerZel-UVResultsOfAllOrders,
    AUTHOR = {Bergelson, V. and Zelada, R.},
     TITLE = {Strongly mixing systems are almost strongly mixing of all
              orders},
JOURNAL = {Ergodic Theory and Dynamical Systems},
    VOLUME = {44},
      YEAR = {2024},
    NUMBER = {6},
     PAGES = {1489--1530},
}

@article{BerZel-NiceRecurrence,
  title={Sets of large values of polynomial multi-correlation functions},
  author={Bergelson, V. and Zelada, R.},
  journal={https://arxiv.org/abs/2605.23050},
  year={2026}
}

@article{zelada2025coexistence,
  title={Coexistence of mixing and rigid behaviors in ergodic theory},
  author={Zelada, R.},
 journal={Ergodic Theory and Dynamical Systems},
  year={2026},
  note={First View, 1-38},
   DOI={10.1017/etds.2026.10339},
}
\bibliographystyle{amsplain}
\vspace{0.5em}
\noindent
{\small Vitaly Bergelson\\
\textsc{Department of Mathematics, The Ohio State University, Columbus, OH 43210, USA}\par\nopagebreak
\noindent
\href{mailto:vitaly@math.ohio-state.edu}
{\texttt{vitaly@math.ohio-state.edu}}
\vspace{0.5em}\\
\noindent
Rigoberto Zelada\\
\textsc{Mathematics Institute. University of Warwick, Coventry, CV4 7AL, UK}\par\nopagebreak
\noindent
\href{mailto:rigozelada@gmail.com}
{\texttt{rigozelada@gmail.com}}}
\end{document}